\documentclass[11pt,letterpaper,reqno]{amsart}

\usepackage[T1]{fontenc}

\usepackage{amsmath}
\usepackage{amssymb}
\usepackage{amsfonts}
\usepackage{amsthm}

\usepackage{enumitem}
\usepackage{booktabs}

\usepackage{xcolor}
\definecolor{darkgreen}{HTML}{006400}
\usepackage[
colorlinks=true,
linkcolor=blue,
citecolor=green,
urlcolor=magenta,
pdfstartview=FitH
]{hyperref}
\usepackage{doi}

\newtheoremstyle{plainnobrackets}
  {\topsep}{\topsep}{\itshape}{} {\bfseries}{.}{0.5em}
  {\thmname{#1}\thmnumber{ #2}\thmnote{ #3}}
\newtheoremstyle{definitionnobrackets}
  {\topsep}{\topsep}{\normalfont}{} {\bfseries}{.}{0.5em}
  {\thmname{#1}\thmnumber{ #2}\thmnote{ #3}}
\newtheoremstyle{remarknobrackets}
  {\topsep}{\topsep}{\normalfont}{} {\itshape}{.}{0.5em}
  {\thmname{#1}\thmnumber{ #2}\thmnote{ #3}}

\theoremstyle{plainnobrackets}
\newtheorem{thm}{Theorem}[section]
\newtheorem{lemma}[thm]{Lemma}
\newtheorem{prop}[thm]{Proposition}
\newtheorem{cor}[thm]{Corollary}

\newtheorem{ques}[thm]{Question}
\newtheorem{conj}[thm]{Conjecture}

\theoremstyle{definitionnobrackets}
\newtheorem{eg}[thm]{Example}
\newtheorem{defin}[thm]{Definition}

\theoremstyle{remarknobrackets}
\newtheorem{rem}[thm]{Remark}

\numberwithin{equation}{section}

\newcommand{\bC}{\mathbb{C}}
\newcommand{\bM}{\mathbb{M}}
\newcommand{\bN}{\mathbb{N}}
\newcommand{\bR}{\mathbb{R}}
\newcommand{\diag}{\operatorname{diag}}
\newcommand{\sym}{\mathrm{sym}}
\newcommand{\qsym}{\mathrm{qsym}}
\newcommand{\trS}{\mathcal{S}}
\newcommand{\eps}{\varepsilon}
\newcommand{\ind}{\mathbf{1}}
\newcommand{\trU}{\mathcal{U}}
\DeclareMathOperator{\Tr}{Tr}
\DeclareMathOperator{\Ree}{Re}

\DeclareMathOperator{\rank}{rank}
\DeclareMathOperator{\ran}{ran}
\newcommand{\opnorm}[1]{\left\lVert #1 \right\rVert_{\infty}}

\begin{document}

\title[Triangle inequalities for symmetric moduli]{Triangle inequalities for operator symmetric moduli and perfect quasi-norms}

\author[J.-C.~Bourin]{Jean-Christophe Bourin}
\address{Universit\'e Marie et Louis Pasteur, CNRS, LmB (UMR 6623), F-25000 Besan\c{c}on, France}
\email{jcbourin@univ-fcomte.fr}

\author[E.-Y.~Lee]{Eun-Young Lee}
\address{Department of Mathematics, KNU-Center for Nonlinear Dynamics, Kyungpook National University, Daegu 702-701, Korea}
\email{eylee89@knu.ac.kr}

\subjclass[2020]{Primary 47A30; Secondary 15A42, 15A60, 47A60}
\keywords{Operator symmetric moduli, spectral order, triangle inequalities, perfect quasi-norms, Ky Fan norms}

\begin{abstract}
For a matrix, or an operator, $Z$, we study the three most natural symmetric moduli, namely the $\ell^1$, $\ell^2$ and $\ell^\infty$ means of $|Z|$ and $|Z^*|$, the last one being the supremum of $|Z|$ and $|Z^*|$ for Olson's spectral order. For such a modulus $|\cdot|_\star$ and a symmetric norm $\|\cdot\|$, we investigate strong triangle inequalities $\||\sum_kA_k|_\star\|\le c\,\|\sum_k|A_k|_\star\|$ and weak ones $\||\sum_kA_k|_\star\|\le c\sum_k\||A_k|_\star\|$, with $c$ independent of the number of summands. We obtain the best constants for several symmetric norms. The functionals $Z\mapsto\||Z|_\star\|$ thus provide natural examples, on $\bM_d$ or $B(\mathcal{H})$, of quasi-norms of a special type, which we call perfect: the best constant in the quasi-triangle inequality for two summands remains valid for any number of summands.
\end{abstract}

\maketitle
\begingroup
\hypersetup{linkcolor=darkgreen}
\tableofcontents
\endgroup

\section{Introduction}

\noindent
The modulus of a complex number satisfies $|\bar z|=|z|$ and the triangle inequality. For $Z\in\bM_d$, the space of complex $d\times d$ matrices, the modulus $|Z|=(Z^*Z)^{1/2}$ keeps neither property: in general $|Z^*|\ne|Z|$, and the triangle inequality fails badly, even after taking norms. For instance, the matrices $X_k=E_{1k}$, $k=1,\ldots,m$, in $\bM_m$ satisfy $\sum_k|X_k|=I$, whereas $\||\sum_kX_k|\|_\infty=\sqrt m$; hence no inequality $\||\sum_kX_k|\|\le c\,\|\sum_k|X_k|\|$ can hold for the operator norm with a constant $c$ independent of $m$. A natural way to restore some symmetry is to replace $|Z|$ by a mean of $|Z|$ and $|Z^*|$. We initiated the study of such symmetric moduli in \cite{BLparall}. The symmetric modulus and the quadratic symmetric modulus of $Z\in\bM_d$ are defined, respectively, as
$$
|Z|_{\sym}= \frac{|Z|+|Z^*|}{2}, \qquad
|Z|_{\qsym}=\sqrt{\frac{|Z|^2+|Z^*|^2}{2}};
$$
they are the $\ell^1$ and $\ell^2$ means of the pair $(|Z|,|Z^*|)$, and the $\ell^\infty$ mean, the maximal modulus $|Z|_\vee$, is defined below by means of Olson's spectral order (Definition~\ref{defmax}). These three moduli coincide with $|Z|$ when $Z$ is normal, and they satisfy $|Z^*|_\star=|Z|_\star$. As we will see, they deserve to be studied for their own sake: they recover triangle inequalities with universal constants, their study involves the spectral order, unitary orbits and majorization, and it leads to a new notion for quasi-norms, which we call perfect.

For a modulus $Z\mapsto|Z|_\star$ of this kind, we call \emph{strong triangle inequality} an inequality of the form
$$
\left\|\left|\sum_{k=1}^m X_k\right|_\star\right\|\le c\left\|\sum_{k=1}^m\left|X_k\right|_\star\right\|
$$
for all $X_1,\ldots,X_m\in\bM_d$ and a symmetric (i.e., unitarily invariant) norm $\|\cdot\|$, with a constant $c$ independent of $m$ and $d$: the sum on the right-hand side lies inside the norm. It implies the \emph{weak triangle inequality} $\||\sum_kX_k|_\star\|\le c\sum_k\||X_k|_\star\|$. For both moduli $|\cdot|_\sym$ and $|\cdot|_\qsym$, a strong triangle inequality holds for all symmetric norms. The first one was obtained in our paper \cite{BLpams}.

\vskip 5pt
\begin{thm}\label{thmBLsym}  Let $\{A_k\}_{k=1}^m$ be in $\bM_d$. Then, for every symmetric norm $\|\cdot\|$,
$$
\left\|\left|\sum_{k=1}^m A_k\right|_{\sym} \right\|\le \sqrt{2} \left\|\sum_{k=1}^m \left|A_k\right|_{\sym}\right\|.
$$
\end{thm}

\vskip 5pt
For $d\ge 3$, the constant $\sqrt{2}$ is optimal for the operator norm, as shown by a simple example due to Zhang \cite{Zhangjlms}. The second one, for the quadratic symmetric modulus, was obtained by Aouichaoui and Bourin \cite{AB}.

\vskip 5pt
\begin{thm}\label{thmABqsym}  Let $\{A_k\}_{k=1}^m$ be in $\bM_d$. Then, for every symmetric norm $\|\cdot\|$,
$$
\left\|\left|\sum_{k=1}^m A_k\right|_{\qsym} \right\|\le 2^{1/4} \left\|\sum_{k=1}^m \left|A_k\right|_{\qsym}\right\|.
$$
\end{thm}

\vskip 5pt
For $d\ge 4$, the constant $2^{1/4}$ is optimal for the operator norm \cite{AB}. For some norms, the constant can be replaced by $1$: in Theorem~\ref{thmBLsym} for the trace norm $\|\cdot\|_1$, since $\||Z|_\sym\|_1=\|Z\|_1$, and in Theorem~\ref{thmABqsym} for the trace norm and the Hilbert--Schmidt norm $\|\cdot\|_2$, as a consequence of Zhang's results \cite{Zhangtriang, Zhangjlms}; see \cite{AB}.

A large part of this paper is concerned with a third modulus, the maximal symmetric modulus, which we introduced in \cite{BLavg}; for short, we will call it the maximal modulus. Its definition relies on the spectral order $\preceq$ introduced by Olson \cite{Olson}. This order is remarkable: whereas the usual order $\le$ is not a lattice order, the spectral order endows the Hermitian matrices, and more generally the Hermitian operators on a Hilbert space, with a lattice structure, extending that of projections. Thus two Hermitian matrices $A$ and $B$ have a supremum $A\vee B$ and an infimum $A\wedge B$. For positive semidefinite matrices, $A\preceq B$ if and only if $A^n\le B^n$ for all $n\in\bN$; precise definitions are recalled in Section~\ref{sec:olson}. For two nonnegative numbers, $a\vee b=\max\{a,b\}=\lim_{p\to\infty}(a^p+b^p)^{1/p}$. Kato \cite{Kato} discovered that the very same formula holds for the supremum in Olson's order, which therefore appears as a natural operator maximum; see also \cite{BLavg} for a short proof.

\vskip 5pt
\begin{thm}\label{thmKato} Let $A,B\in\bM_d$ be positive semidefinite. Then
$$
A\vee B=\lim_{p\to\infty}\left(A^p+B^p\right)^{1/p}.
$$
\end{thm}

\vskip 5pt
Since $2^{1/p}\to 1$, $A\vee B$ is of course also the limit of the $p$-means $\left((A^p+B^p)/2\right)^{1/p}$. Moreover, if $1\le p\le q$, the operator concavity of $t\mapsto t^{p/q}$ and the operator monotonicity of $t\mapsto t^{1/p}$ show that
$$
\left(\frac{A^p+B^p}{2}\right)^{1/p}\le\left(\frac{A^q+B^q}{2}\right)^{1/q},
$$
that is, these means form a nondecreasing family for the usual order \cite{BLavg}. This leads to the following definition.

\vskip 5pt
\begin{defin}\label{defmax} The maximal symmetric modulus, or maximal modulus, of $Z\in\bM_d$ is
$$
|Z|_\vee=\lim_{p\to\infty}\left(\frac{|Z|^p+|Z^*|^p}{2}\right)^{1/p}=|Z|\vee|Z^*|.
$$
\end{defin}

\vskip 5pt
Thus, as already pointed out in \cite{BLhybrid}, the three moduli $|Z|_\sym$, $|Z|_\qsym$ and $|Z|_\vee$ are the $\ell^1$, $\ell^2$ and $\ell^\infty$ means of the pair $(|Z|,|Z^*|)$, that is, the cases $p=1$, $p=2$ and $p=\infty$ of the power moduli
$$
|Z|_p=\left(\frac{|Z|^p+|Z^*|^p}{2}\right)^{1/p}, \qquad 1\le p\le\infty,
$$
so that $|Z|_1=|Z|_\sym$, $|Z|_2=|Z|_\qsym$ and $|Z|_\infty=|Z|_\vee$. By the monotonicity mentioned above,
$$
|Z|_\sym\le|Z|_\qsym\le|Z|_\vee,
$$
and these inequalities still hold after squaring, see Proposition~\ref{propball}.

A large part of this paper is devoted to strong triangle inequalities for the maximal modulus, that is, inequalities
\begin{equation}\label{eq:STI}
\left\|\left|\sum_{k=1}^m A_k\right|_{\vee} \right\|\le c \left\|\sum_{k=1}^m \left|A_k\right|_{\vee}\right\|
\end{equation}
for all $A_1,\ldots,A_m\in\bM_d$ and all symmetric norms $\|\cdot\|$, with a constant $c$ independent of $m$ and $d$. We determine the best constants, for all symmetric norms and for some particular ones. For the Schatten $p$-norm, the best constant is $2^{1/p}$, already in $\bM_2$ (Theorem~\ref{thmSchatten}). In particular, it is $1$ for the operator norm, $\sqrt2$ for the Hilbert--Schmidt norm and $2$ for the trace norm, and $2$ is the best constant valid for all symmetric norms (Corollary~\ref{corallnorms}).

The other theme of this paper is the weak triangle inequality. It leads to a notion which seems to be new, and which is the second main object of this paper. A quasi-norm $N$ satisfies $N(x+y)\le c\,(N(x)+N(y))$ for some constant $c$; let $\kappa_2(N)$ be the best such constant, and $\kappa_m(N)$ the best constant for $m$ summands. Iterating the quasi-triangle inequality only gives $\kappa_m(N)\le\kappa_2(N)^{\lceil\log_2m\rceil}$, and $\kappa_m(N)$ may indeed grow with $m$ (Remark~\ref{remperfectfinite}). We say that $N$ is \emph{semi-perfect} when $\kappa_\infty(N)=\sup_m\kappa_m(N)$ is finite, that is, when a single constant works for any number of summands; this amounts to the classical notion of a normable quasi-norm, since it means that $\nu\le N\le\kappa_\infty(N)\,\nu$ for some norm $\nu$ (Proposition~\ref{propperfect}). We say that $N$ is \emph{perfect} when, moreover, the two-term constant works for any number of summands: $\kappa_\infty(N)=\kappa_2(N)$ (Definition~\ref{defperfect}). A weak triangle inequality for a modulus $|\cdot|_\star$ and a symmetric norm, with a constant independent of $m$, says precisely that $Z\mapsto\||Z|_\star\|$ is semi-perfect, and it turns out that, in many cases, these functionals are perfect, with constants independent of the dimension. Symmetric moduli thus provide a large family of perfect quasi-norms on matrix and operator spaces, which are not norms in general. From this point of view, Theorem~\ref{thmBLsym} shows that $Z\mapsto\||Z|_\sym\|$ is semi-perfect with constant $\sqrt2$, and we show that it is perfect for the operator norm and $d\ge4$: $\sqrt2$ is optimal, already for two summands (Theorem~\ref{thmweaksym}); for the quadratic symmetric modulus, $Z\mapsto\||Z|_\qsym\|$ is a norm (Proposition~\ref{propweakqsym}). For the maximal modulus and the Schatten norms, $Z\mapsto\||Z|_\vee\|_p$ is perfect, and its constant is the same as the best constant in the strong triangle inequality, namely $2^{1/p}$ (Corollary~\ref{corweak}). Since the unitary orbit inequality conjectured in \cite[Conjecture~3.12]{BLavg}, an analogue for $|\cdot|_\vee$ of Zhang's theorem for $|\cdot|_\qsym$ \cite{Zhangtriang}, would give the weak inequality with $c=1$, this is a clear quantitative disproof of this conjecture; see also Colbrook \cite{Colbrook}, who first noticed that it fails.

The best constants which are known for the three moduli are gathered in Table~\ref{tab:constants}. They are suprema over the dimension $d$; for the operator norm and the symmetric modulus, they are attained for $d\ge3$ (strong inequality) and $d\ge4$ (weak inequality), and for the quadratic symmetric modulus, the strong constant $2^{1/4}$ is attained for $d\ge4$.

\begin{table}[ht]
\begin{center}
\begin{tabular}{llccc}
\toprule
 & & $|\cdot|_\sym$ & $|\cdot|_\qsym$ & $|\cdot|_\vee$\\
\midrule
strong & all symmetric norms & $\sqrt2$ & $2^{1/4}$ & $2$\\
 & operator norm & $\sqrt2$ & $2^{1/4}$ & $1$\\
 & trace norm & $1$ & $1$ & $2$\\
\midrule
weak & all symmetric norms & $\sqrt2$ & $1$ & $2$\\
 & operator norm & $\sqrt2$ & $1$ & $1$\\
 & trace norm & $1$ & $1$ & $2$\\
\bottomrule
\end{tabular}
\end{center}
\caption{Best constants in the strong and weak triangle inequalities. See Theorems~\ref{thmBLsym} and \ref{thmABqsym} and the comments following them, Theorems~\ref{thmSchatten} and \ref{thmweaksym}, Corollaries~\ref{corallnorms} and \ref{corweak}, Proposition~\ref{propweakqsym} and Remark~\ref{remorbit}.}
\label{tab:constants}
\end{table}

Section~\ref{sec:perfect} is devoted to perfect quasi-norms. Section~\ref{sec:olson} deals with Olson's order and the maximal modulus: we recall the known facts that we need, sometimes with new proofs, and we establish a few new properties, in particular on the eigenvalues of $|Z|_\vee$. Section~\ref{sec:matrix} deals with strong triangle inequalities for the maximal modulus: we determine the best constants for the Schatten and Ky Fan norms. Section~\ref{sec:weak} is devoted to weak triangle inequalities, for the three moduli; it also contains a study of the Hilbert--Schmidt norm for the symmetric modulus. Section~\ref{sec:inf} is devoted to operators on an infinite dimensional Hilbert space: as for the quadratic symmetric modulus \cite{AB}, the extension of the triangle inequalities to this setting is not merely formal, and requires different proofs; we also obtain triangle inequalities for the essential norm. The last two sections are complements. Section~\ref{sec:inclcont} gathers inclusion properties of the images of the unit ball under the moduli $|Z|_p$, and continuity properties of $Z\mapsto|Z|_\vee$: we characterize the matrices, and the compact operators, at which this map is continuous. Finally, Section~\ref{sec:open} gathers a few results and open problems, in particular on the power moduli $|Z|_p$, $p\notin\{1,2,\infty\}$.

\emph{Notation.} Throughout the paper, $\bM_d$ is the space of complex $d\times d$ matrices and $\bM_d^+$ its cone of positive semidefinite matrices; $B(\mathcal{H})$ is the algebra of bounded operators on a separable Hilbert space $\mathcal{H}$, and $\mathcal{K}(\mathcal{H})$ the ideal of compact operators. A symmetric norm $\|\cdot\|$ is a unitarily invariant norm: $\|UXV\|=\|X\|$ for all unitaries $U,V$. We denote by $\|\cdot\|_\infty$ the operator norm, by $\|\cdot\|_p$, $1\le p<\infty$, the Schatten $p$-norm, and by $\|\cdot\|_{(k)}$ the Ky Fan $k$-norm, the sum of the $k$ largest singular values. Proofs of published results are not reproduced, except when we give a new argument.

\section{Perfect quasi-norms}\label{sec:perfect}

\noindent
Let $V$ be a real or complex vector space. We first recall the classical notion of a quasi-norm; see, e.g., Kalton \cite{Kalton}.

\vskip 5pt
\begin{defin}\label{defquasi} A \emph{quasi-norm} on $V$ is a map $N:V\to[0,\infty)$ such that $N(x)=0$ only for $x=0$, $N(\lambda x)=|\lambda|N(x)$ for all scalars $\lambda$, and, for some constant $c\ge1$,
$$
N(x+y)\le c\,\bigl(N(x)+N(y)\bigr),\qquad x,y\in V.
$$
\end{defin}

\vskip 5pt
For a map $N:V\to[0,\infty)$ such that $N(x)=0$ only for $x=0$ and $N(\lambda x)=|\lambda|N(x)$ for all scalars $\lambda$, and for $m\ge1$, let
$$
\kappa_m(N)=\sup\left\{\frac{N(x_1+\cdots+x_m)}{N(x_1)+\cdots+N(x_m)}\,:\,x_1,\ldots,x_m\in V\ \text{not all zero}\right\}\in[1,\infty],
$$
and $\kappa_\infty(N)=\sup_m\kappa_m(N)$. Taking $x_m=0$ shows that $\kappa_1(N)=1\le\kappa_2(N)\le\kappa_3(N)\le\cdots$. Thus $N$ is a quasi-norm if and only if $\kappa_2(N)<\infty$, and $\kappa_2(N)$ is then the best constant $c$ in Definition~\ref{defquasi}. Iterating the quasi-triangle inequality only gives $\kappa_m(N)\le\kappa_2(N)^{\lceil\log_2m\rceil}$, and $\kappa_m(N)$ may indeed grow with $m$ (Remark~\ref{remperfectfinite}).

\vskip 5pt
\begin{defin}\label{defperfect} A quasi-norm $N$ on $V$ is \emph{semi-perfect with constant $c$} if
$$
N(x_1+\cdots+x_m)\le c\,\bigl(N(x_1)+\cdots+N(x_m)\bigr)
$$
for every $m\ge1$ and all $x_1,\ldots,x_m\in V$, that is, if $\kappa_\infty(N)\le c$. We say that $N$ is \emph{perfect} if it is semi-perfect and $\kappa_\infty(N)=\kappa_2(N)$: the best constant for two summands is valid for any number of summands. We then call $\kappa_2(N)=\kappa_\infty(N)$ the constant of $N$.
\end{defin}

\vskip 5pt
The norms are exactly the perfect quasi-norms with constant $1$. By Proposition~\ref{propperfect} and Remark~\ref{remenvelope} below, the semi-perfect quasi-norms are exactly the normable ones, that is, those which are equivalent to a norm. In finite dimension, every quasi-norm is semi-perfect (Remark~\ref{remperfectfinite}); the relevant information is then the value of $\kappa_\infty(N)$, its dependence on the dimension, and whether $N$ is perfect.

\vskip 5pt
\begin{rem}\label{remperfectmod} Let $V$ be one of the spaces $\bM_d$, $B(\mathcal{H})$ or $\mathcal{K}(\mathcal{H})$. Let $|\cdot|_\star$ be one of the moduli $|\cdot|_\sym$, $|\cdot|_\qsym$, $|\cdot|_\vee$, let $\|\cdot\|$ be a symmetric norm if $V=\bM_d$, and a Ky Fan norm $\|\cdot\|_{(k)}$ if $V=B(\mathcal{H})$ or $\mathcal{K}(\mathcal{H})$, and put $N(Z)=\||Z|_\star\|$ for $Z\in V$. Then $N(Z)=0$ only for $Z=0$, and $N(\lambda Z)=|\lambda|N(Z)$. The weak triangle inequality for $|\cdot|_\star$ and $\|\cdot\|$ with constant $c$ says exactly that $\kappa_\infty(N)\le c$; no a priori quasi-norm property is needed, since the case $m=2$ of the weak inequality gives it. Since $\|\sum_k|A_k|_\star\|\le\sum_k\||A_k|_\star\|$, the strong inequality implies the weak one. Hence $N$ is a semi-perfect quasi-norm on $V$ with constant $\sqrt2$, $1$ and $2$ for $|\cdot|_\sym$, $|\cdot|_\qsym$ and $|\cdot|_\vee$ respectively: on $\bM_d$, for every symmetric norm, by Theorem~\ref{thmBLsym}, Proposition~\ref{propweakqsym} and Corollary~\ref{corallnorms}; on $B(\mathcal{H})$, hence on its subspace $\mathcal{K}(\mathcal{H})$, for the Ky Fan norms, by Theorems~\ref{thmsymBH} and \ref{thmSTIinf}(ii). In particular, $Z\mapsto\||Z|_\qsym\|$ is a norm. Moreover, $N$ is perfect, with a constant which does not depend on the dimension, in the following cases: for $|\cdot|_\sym$ and the operator norm, with constant $\sqrt2$, on $\bM_d$ for $d\ge4$ and on $B(\mathcal{H})$ (Theorems~\ref{thmweaksym} and \ref{thmsymBH}); for $|\cdot|_\vee$ and the Schatten $p$-norms, with constant $2^{1/p}$, on $\bM_d$ for $d\ge2$ (Corollary~\ref{corweak} and Remark~\ref{remperfect}); for $|\cdot|_\vee$ and the Ky Fan $k$-norms, $2\le k\le d$, with constant $2$ (Remark~\ref{remorbit}). The best constants are discussed in Section~\ref{sec:weak}.
\end{rem}

\vskip 5pt
With Definition~\ref{defperfect} and Remark~\ref{remperfectmod}, the reader may go directly to the core of the paper, Sections~\ref{sec:olson}--\ref{sec:inf}. For the sake of completeness, we collect in the rest of this section some facts on semi-perfect and perfect quasi-norms.

\vskip 5pt
\begin{prop}\label{propperfect} Let $N:V\to[0,\infty)$ satisfy $N(x)=0$ only for $x=0$ and $N(\lambda x)=|\lambda|N(x)$ for all scalars $\lambda$, and let $c\ge1$. For $x\in V$, put
$$
\nu(x)=\inf\Bigl\{\sum_{k=1}^mN(x_k)\,:\,m\ge1,\ x_1,\ldots,x_m\in V,\ x_1+\cdots+x_m=x\Bigr\}.
$$
The following conditions are equivalent:
\begin{enumerate}
\item[(i)] $\kappa_\infty(N)\le c$, that is, $N$ is a semi-perfect quasi-norm with constant $c$;
\item[(ii)] there exists a norm $\nu'$ on $V$ such that $\nu'\le N\le c\,\nu'$;
\item[(iii)] $\nu$ is a norm on $V$ and $N\le c\,\nu$.
\end{enumerate}
Moreover, $\nu$ is then the largest norm below $N$, and $\kappa_\infty(N)=\sup_{x\ne0}N(x)/\nu(x)$.
\end{prop}

\vskip 5pt
\begin{proof} We first note two properties of $\nu$ which hold without any assumption.

(a) $\nu\le N$: take $m=1$ and $x_1=x$ in the definition of $\nu$.

(b) $\nu$ is subadditive and absolutely homogeneous. Let $x,y\in V$ and $\eps>0$. Choose decompositions $x=x_1+\cdots+x_m$ and $y=y_1+\cdots+y_n$ with $\sum_kN(x_k)\le\nu(x)+\eps$ and $\sum_lN(y_l)\le\nu(y)+\eps$. Then $x+y=x_1+\cdots+x_m+y_1+\cdots+y_n$ is a decomposition of $x+y$, so that $\nu(x+y)\le\nu(x)+\nu(y)+2\eps$. Next, let $\lambda\ne0$. The map $(x_1,\ldots,x_m)\mapsto(\lambda x_1,\ldots,\lambda x_m)$ is a bijection from the decompositions of $x$ onto those of $\lambda x$, and $\sum_kN(\lambda x_k)=|\lambda|\sum_kN(x_k)$. Hence $\nu(\lambda x)=|\lambda|\nu(x)$; this also holds for $\lambda=0$, since $\nu(0)\le N(0)=0$.

Thus $\nu$ is a seminorm, and it is a norm as soon as $\nu(x)>0$ for $x\ne0$.

(i)$\Rightarrow$(iii). If $x=x_1+\cdots+x_m$, then $N(x)\le c\sum_kN(x_k)$ by (i). Taking the infimum over all decompositions gives $N(x)\le c\,\nu(x)$. In particular, $\nu(x)\ge N(x)/c>0$ for $x\ne0$, so that $\nu$ is a norm by (b).

(iii)$\Rightarrow$(ii). Take $\nu'=\nu$ and use (a).

(ii)$\Rightarrow$(i). For $x_1,\ldots,x_m\in V$,
$$
N\Bigl(\sum_kx_k\Bigr)\le c\,\nu'\Bigl(\sum_kx_k\Bigr)\le c\sum_k\nu'(x_k)\le c\sum_kN(x_k).
$$

If $\nu'$ is a norm with $\nu'\le N$, then for every decomposition $x=x_1+\cdots+x_m$ we have $\nu'(x)\le\sum_k\nu'(x_k)\le\sum_kN(x_k)$, hence $\nu'\le\nu$. Finally, by (i)$\Rightarrow$(iii), any constant $c$ in (i) satisfies $c\ge c_0:=\sup_{x\ne0}N(x)/\nu(x)$. Conversely, if $c_0<\infty$, then $\nu$ is a norm, as $\nu\ge N/c_0$, with $\nu\le N\le c_0\nu$, and (ii)$\Rightarrow$(i) shows that $N$ is semi-perfect with constant $c_0$. Hence $\kappa_\infty(N)=c_0$.
\end{proof}

\vskip 5pt
\begin{rem}\label{remenvelope} The norm $\nu$ of Proposition~\ref{propperfect} is the norm of the Banach envelope of $N$, cf.\ Kalton \cite{Kalton}: the open unit ball $\{\nu<1\}$ is the convex hull of the open unit ball $B_N=\{N<1\}$. Indeed, if $x=\sum_kt_ky_k$ is a convex combination with $N(y_k)<1$, then $\nu(x)\le\sum_kt_kN(y_k)<1$. Conversely, if $x\ne0$ and $\nu(x)<1$, choose $x=x_1+\cdots+x_m$ with nonzero $x_k$ and $s=\sum_kN(x_k)<1$; then $x=\sum_kt_k(x_k/t_k)$ with $t_k=N(x_k)/s$ and $N(x_k/t_k)=s<1$. Consequently, $N$ is a semi-perfect quasi-norm with constant $c$ if and only if $\operatorname{conv}B_N\subset c\,B_N$. Thus the semi-perfect quasi-norms are the normable quasi-norms, that is, those which are equivalent to a norm, or equivalently to the norm of their Banach envelope, and $\kappa_\infty(N)$ measures this equivalence; in this sense, semi-perfect quasi-norms are classical. What seems to be new is the notion of a perfect quasi-norm, for which this equivalence constant is already determined by two summands, and the fact that it contains natural functionals such as $Z\mapsto\||Z|_\star\|$.
\end{rem}

\vskip 5pt
\begin{rem}\label{remperfectfinite} In finite dimension, every quasi-norm $N$ is semi-perfect. Indeed, let $e_1,\ldots,e_n$ be a basis of $V$ over $\bR$, and $\|\sum_jt_je_j\|_1=\sum_j|t_j|$ for $t_j\in\bR$. By homogeneity and by iterating the quasi-triangle inequality, $N\le C\|\cdot\|_1$ for some constant $C$. If there were vectors $y_i$ with $\|y_i\|_1=1$ and $N(y_i)\to0$, then, by compactness, a subsequence would converge to some $y$ with $\|y\|_1=1$, and $N(y)\le\kappa_2(N)\bigl(C\|y-y_i\|_1+N(y_i)\bigr)\to0$ along this subsequence, a contradiction. Hence $N\ge\eps\|\cdot\|_1$ for some $\eps>0$, so that $\nu\ge\eps\|\cdot\|_1$, since every norm below $N$ is below $\nu$ (see the proof of Proposition~\ref{propperfect}). Thus $\nu$ is a norm and $N\le C\|\cdot\|_1\le(C/\eps)\,\nu$, so that $\kappa_\infty(N)\le C/\eps$ by Proposition~\ref{propperfect}. The point is the value of $\kappa_\infty(N)$, which may be much larger than $\kappa_2(N)$ and may grow with the dimension. For instance, let $N(x)=\bigl(\sum_{j=1}^d|x_j|^{1/2}\bigr)^2$ on $\bR^d$. Then $\kappa_m(N)=\min\{m,d\}$ for every $m\ge1$. Indeed, $N^{1/2}$ is subadditive, so that the Cauchy--Schwarz inequality gives
$$
N(x_1+\cdots+x_m)\le\Bigl(\sum_{k=1}^mN(x_k)^{1/2}\Bigr)^2\le m\sum_{k=1}^mN(x_k);
$$
also $\|x\|_1\le N(x)\le d\,\|x\|_1$, hence $N(\sum_kx_k)\le d\sum_k\|x_k\|_1\le d\sum_kN(x_k)$; and $x_k=e_k$ for $k\le\min\{m,d\}$, $x_k=0$ otherwise, gives equality. Thus $\kappa_2(N)=2$ and $\kappa_\infty(N)=d$: $N$ is perfect for $d\le2$, and not for $d\ge3$. Here $\nu=\|\cdot\|_1$, since $\|\cdot\|_1\le N$ and $\nu(x)\le\sum_jN(x_je_j)=\|x\|_1$. On the sequence space $\ell^{1/2}$, $\kappa_m(N)=m$ for all $m$, so that this quasi-norm is not semi-perfect.
\end{rem}

\vskip 5pt
\begin{rem}\label{remcountable} \emph{The infimum defining $\nu$ can be taken over a countable set.} Let $V$ be a normed space, with norm $\|\cdot\|_V$, and let $N$ be as in Proposition~\ref{propperfect}, with $N\le C\|\cdot\|_V$ for some constant $C$; by homogeneity, this holds as soon as $N$ is continuous at $0$. Suppose that there is a countable set $D\subset V$ such that
\begin{equation}\label{eq:Ndense}
\text{for all } x\in V \text{ and } \eps>0, \text{ there is } d\in D \text{ with } \|x-d\|_V<\eps \text{ and } N(d)<N(x)+\eps.
\end{equation}
Then, for every $x\in V$,
\begin{equation}\label{eq:nucountable}
\nu(x)=\inf\Bigl\{\sum_{k=1}^mN(d_k)+C\Bigl\|x-\sum_{k=1}^md_k\Bigr\|_V\,:\,m\ge1,\ d_1,\ldots,d_m\in D\Bigr\}.
\end{equation}
The index set $\bigcup_mD^m$ is countable and does not depend on $x$: thus $\nu$ is the infimum of a sequence of $C$-Lipschitz functions, and any enumeration of $\bigcup_mD^m$ gives a nonincreasing sequence of upper bounds converging to $\nu(x)$. Indeed, as $\nu\le N\le C\|\cdot\|_V$, the subadditivity of $\nu$ gives $\nu(x)\le\sum_k\nu(d_k)+\nu(x-\sum_kd_k)$, which is at most the quantity in \eqref{eq:nucountable}. Conversely, given $\eps>0$ and a decomposition $x=x_1+\cdots+x_m$ with $\sum_kN(x_k)<\nu(x)+\eps$, choose $d_k\in D$ with $\|x_k-d_k\|_V<\eps/(Cm)$ and $N(d_k)<N(x_k)+\eps/m$; then $\sum_kN(d_k)+C\|x-\sum_kd_k\|_V<\nu(x)+3\eps$. If $V$ has finite real dimension $n$, one may moreover restrict to $m\le n+1$, both in the definition of $\nu$ and in \eqref{eq:nucountable}: for $r>\nu(x)$, Remark~\ref{remenvelope} shows that $x/r\in\operatorname{conv}B_N$, and Carath\'eodory's theorem writes $x/r$ as a convex combination of at most $n+1$ points of $B_N$. For $V=\bM_d$, $n=2d^2$.

Condition \eqref{eq:Ndense} holds for every countable dense subset $D$ as soon as $V$ is separable and $N$ is upper semicontinuous, in particular continuous. This applies to $V=\mathcal{K}(\mathcal{H})$ with the operator norm and $N(Z)=\||Z|_\star\|_{(k)}$, where $|\cdot|_\star=|\cdot|_\sym$ or $|\cdot|_\qsym$ and $\|\cdot\|_{(k)}$ is a Ky Fan norm, since $Z\mapsto|Z|$ is norm continuous and $\|\cdot\|_{(k)}\le k\opnorm{\cdot}$; and to $V=\bM_d$, with $D$ the set of matrices with entries in $\mathbb{Q}+i\mathbb{Q}$, for every symmetric norm.

For the maximal modulus, $N(Z)=\||Z|_\vee\|$ is not continuous, but \eqref{eq:Ndense} still holds for $V=\bM_d$ and every symmetric norm, and for $V=\mathcal{K}(\mathcal{H})$ and the Ky Fan norms; see Remark~\ref{remcountablemax}.

Lower bounds for $\nu$ are given by duality. If $\varphi$ is a linear functional on $V$ with $|\varphi|\le N$, then $|\varphi(x)|\le\sum_k|\varphi(x_k)|\le\sum_kN(x_k)$ for every decomposition $x=x_1+\cdots+x_m$, so that $|\varphi|\le\nu$; conversely, the Hahn--Banach theorem yields such a $\varphi$ with $\varphi(x)=\nu(x)$. Hence
$$
\nu(x)=\max\bigl\{|\varphi(x)|\,:\,\varphi \text{ linear on } V,\ |\varphi|\le N\bigr\}.
$$
The constant $\kappa_\infty(N)=\sup_{x\ne0}N(x)/\nu(x)$ is thus bounded from below by exhibiting decompositions, and from above by exhibiting such functionals.
\end{rem}

\section{Olson's order and the maximal modulus}\label{sec:olson}

\noindent
In this section, we work in the matrix setting. The statements which do not involve eigenvalues or traces extend without difficulty to operators on a Hilbert space. For a Hermitian $A\in\bM_d$, $\lambda_1(A)\ge\cdots\ge\lambda_d(A)$ are the eigenvalues of $A$ in nonincreasing order, and for $Z\in\bM_d$, $s_j(Z)=\lambda_j(|Z|)$ are the singular values of $Z$, so that $\|Z\|_{(k)}=\sum_{j=1}^ks_j(Z)$. For Hermitian $A,B\in\bM_d$, the weak majorization $A\prec_w B$ means that $\sum_{j=1}^k\lambda_j(A)\le\sum_{j=1}^k\lambda_j(B)$ for $k=1,\ldots,d$. If $A,B\in\bM_d^+$, then $A\prec_wB$ if and only if $\|A\|\le\|B\|$ for all symmetric norms, by the Fan dominance principle \cite[Theorem~IV.2.2]{BhatiaMA}. For a Hermitian $A\in\bM_d$ and an interval $\Omega\subset\bR$, the spectral projection of $A$ corresponding to $\Omega$ is denoted by $\ind_\Omega(A)$: it is $f(A)$ for the indicator function $f=\ind_\Omega$. We also use the shorter notation $E_A(t)=\ind_{(t,\infty)}(A)$, $t\in\bR$, which lightens the formulas involving suprema and infima of spectral projections. For $A\in\bM_d^+$, we have the layer cake representation
\begin{equation}\label{eq:layer}
A=\int_0^\infty \ind_{(t,\infty)}(A)\,dt,
\end{equation}
which is just the matrix version, through the functional calculus, of the scalar identity $a=\int_0^\infty\ind_{(t,\infty)}(a)\,dt$, $a\ge 0$. This simple formula is nevertheless essential in this paper: combined with the spectral order, it gives the formula \eqref{eq:joinmeet} for $A\vee B$ below, and it underlies the rank arguments of Remark~\ref{remeig} and Section~\ref{subsec:STIinf}.

\subsection{The spectral order}

For Hermitian $A,B\in\bM_d$, Olson's spectral order is defined by $A\preceq B$ if $\ind_{(t,\infty)}(A)\le \ind_{(t,\infty)}(B)$ for all $t\in\bR$ \cite{Olson}. For positive semidefinite matrices, it is characterized as follows; see Remark~\ref{remhist} for references.

\vskip 5pt
\begin{prop}\label{propOlson} For $A,B\in\bM_d^+$, the following conditions are equivalent:
\begin{enumerate}
\item[(i)] $\ind_{(t,\infty)}(A)\le \ind_{(t,\infty)}(B)$ for all $t>0$;
\item[(ii)] $f(A)\le f(B)$ for all nondecreasing functions $f:[0,\infty)\to[0,\infty)$;
\item[(iii)] $A^n\le B^n$ for all integers $n\ge 1$.
\end{enumerate}
These conditions hold if and only if $A\preceq B$.
\end{prop}

\vskip 5pt
\begin{rem}\label{remOlson} Taking $n=1$, $A\preceq B$ implies $A\le B$, but the converse fails: $A\le B$ does not entail $A^2\le B^2$. If $A\preceq B$, then $A^p\preceq B^p$ for every $p>0$, since $\ind_{(t,\infty)}(A^p)=\ind_{(t^{1/p},\infty)}(A)$ for $t>0$; hence $A^p\le B^p$. For invertible $A,B\in\bM_d^+$, condition (iii) shows that $A\preceq B$ if and only if $B^{-1}\preceq A^{-1}$ \cite{BLavg}.
\end{rem}

\vskip 5pt
For two projections $P,Q$, $P\vee Q$ and $P\wedge Q$ denote the projections onto $\ran P+\ran Q$ and $\ran P\cap\ran Q$. If $A,B\in\bM_d^+$, the families $t\mapsto E_A(t)\vee E_B(t)$ and $t\mapsto E_A(t)\wedge E_B(t)$, $t\ge 0$, are nonincreasing, piecewise constant, right continuous, and vanish for large $t$. Hence they are the spectral families of two matrices of $\bM_d^+$, namely
\begin{equation}\label{eq:joinmeet}
A\vee B=\int_0^\infty E_A(t)\vee E_B(t)\,dt,\qquad A\wedge B=\int_0^\infty E_A(t)\wedge E_B(t)\,dt.
\end{equation}
By Proposition~\ref{propOlson}(i), $A\vee B$ is the least upper bound and $A\wedge B$ the greatest lower bound of $A$ and $B$ for $\preceq$; thus $(\bM_d^+,\preceq)$ is a lattice \cite{Olson, BLavg}. Kato's formula (Theorem~\ref{thmKato}) gives another description of $A\vee B$. Its counterpart for the meet is due to Ando \cite[Lemma~6.15]{Ando}: if $A,B\in\bM_d^+$ are invertible, then
$$
A\wedge B=\lim_{p\to\infty}\left(A^{-p}+B^{-p}\right)^{-1/p}.
$$

\vskip 5pt
\begin{eg}[{\cite[Example~3.4]{BLavg}}]\label{eg:join} Let
$$
A=\begin{bmatrix} 1&0\\ 0&0\end{bmatrix},\qquad B=\begin{bmatrix} 1&1\\ 1&1\end{bmatrix}=2R,\quad\text{where } R=\frac12\begin{bmatrix} 1&1\\ 1&1\end{bmatrix}.
$$
For $0\le t<1$, $E_A(t)\vee E_B(t)=A\vee R=I$; for $1\le t<2$, $E_A(t)\vee E_B(t)=R$; for $t\ge 2$, it vanishes. By \eqref{eq:joinmeet},
$$
A\vee B=I+R=\begin{bmatrix} 3/2&1/2\\ 1/2&3/2\end{bmatrix},
$$
whereas $A\wedge B=0$. Note that $\Tr A\vee B=\Tr(A+B)$.
\end{eg}

\vskip 5pt
The last observation in Example~\ref{eg:join} is explained by the following Grassmann formula for the spectral order, recently obtained by Aouichaoui and Lee \cite[Theorem~2.1 and Corollary~2.2]{AL}; for two projections, it reduces to $\dim(\ran P+\ran Q)+\dim(\ran P\cap\ran Q)=\dim\ran P+\dim\ran Q$.

\vskip 5pt
\begin{thm}\label{thmGrassmann} Let $A,B\in\bM_d$ be Hermitian. Then $(A\vee B)\oplus(A\wedge B)$ is unitarily equivalent to $A\oplus B$. In particular, if $A,B\in\bM_d^+$, then
$$
\Tr A\vee B+\Tr A\wedge B=\Tr A+\Tr B,
$$
and $\Tr A\vee B=\Tr(A+B)$ if and only if $\ran A\cap\ran B=\{0\}$.
\end{thm}

\vskip 5pt
In \cite[Corollary~3.8]{BLavg}, it is shown that the supremum of two positive matrices is weakly majorized by their sum. This complements Ando's supermajorization $A\vee B\prec^w A^{\downarrow}\vee B^{\downarrow}$, where $X^\downarrow$ is the diagonal matrix with the eigenvalues of $X$ in nonincreasing order \cite[Theorem~6.16]{Ando}. Theorem~\ref{thmGrassmann} provides a short alternative proof.

\vskip 5pt
\begin{cor}\label{corwmaj} Let $A,B\in\bM_d^+$. Then $A\vee B\prec_w A+B$.
\end{cor}

\vskip 5pt
\begin{proof} By Theorem~\ref{thmGrassmann}, the eigenvalues of $A\vee B$, counted with multiplicities, form a sub-multiset of those of $A\oplus B$, hence $\lambda_j(A\vee B)\le\lambda_j(A\oplus B)$ for $j=1,\ldots,d$. Let $X=\begin{bmatrix} A^{1/2}&B^{1/2}\end{bmatrix}\in\bM_{d,2d}$. Then $XX^*=A+B$, and $A\oplus B$ is the pinching of
$$
X^*X=\begin{bmatrix} A&A^{1/2}B^{1/2}\\ B^{1/2}A^{1/2}&B\end{bmatrix},
$$
whose eigenvalues are those of $A+B$ together with $d$ zeros. Since a pinching is majorized by the matrix it comes from \cite[Chapter~II]{BhatiaMA}, $\sum_{j=1}^k\lambda_j(A\oplus B)\le\sum_{j=1}^k\lambda_j(A+B)$ for $k\le d$, and the proof is complete.
\end{proof}

\vskip 5pt
\begin{rem}\label{remSababheh} Sababheh \cite{Sababheh} obtained independently a distributional version of Theorem~\ref{thmGrassmann} for positive $\tau$-measurable operators affiliated with a semifinite von Neumann algebra $(\mathcal{M},\tau)$, namely $d_{A\vee B}(t)+d_{A\wedge B}(t)=d_A(t)+d_B(t)$, where $d_X(t)=\tau(E_X(t))$, and he extended Corollary~\ref{corwmaj} to this setting and to finite families: $A_1\vee\cdots\vee A_m\prec\prec A_1+\cdots+A_m$, thus proving \cite[Conjecture~3.10]{BLavg}. His proof also relies on the Grassmann formula.
\end{rem}

\subsection{The maximal modulus}\label{subsec:maxmod}

We now collect some properties of $|Z|_\vee=|Z|\vee|Z^*|$. For $t>0$ and $Z\in\bM_d$, we put
$$
P_t(Z)=E_{|Z|}(t),\qquad Q_t(Z)=E_{|Z^*|}(t),
$$
so that, by \eqref{eq:joinmeet}, $E_{|Z|_\vee}(t)=P_t(Z)\vee Q_t(Z)$ and $|Z|_\vee=\int_0^\infty P_t(Z)\vee Q_t(Z)\,dt$.

\vskip 5pt
\begin{lemma}\label{lembasic} Let $Z\in\bM_d$.
\begin{enumerate}
\item[(a)] $|Z^*|_\vee=|Z|_\vee$, $|\alpha Z|_\vee=|\alpha|\,|Z|_\vee$ for $\alpha\in\bC$, $|UZU^*|_\vee=U|Z|_\vee U^*$ for every unitary $U$, and $|Z\oplus W|_\vee=|Z|_\vee\oplus|W|_\vee$ for $W\in\bM_n$.
\item[(b)] If $|Z|$ and $|Z^*|$ commute, for instance if $Z$ is normal, let $\{e_i\}$ be an orthonormal basis such that $|Z|e_i=a_ie_i$ and $|Z^*|e_i=b_ie_i$. Then $|Z|_\vee e_i=\max\{a_i,b_i\}e_i$. In particular, $|Z|_\vee=|Z|$ if $Z$ is normal.
\item[(c)] $|Z|^p\le|Z|_\vee^p$ and $|Z^*|^p\le|Z|_\vee^p$ for all $p>0$, and $\||Z|_\vee\|_\infty=\|Z\|_\infty$.
\item[(d)] $\ran|Z|_\vee=\ran Z+\ran Z^*$; hence $\rank|Z|_\vee=\dim(\ran Z+\ran Z^*)$.
\item[(e)] If $Z$ is a partial isometry with initial projection $P=Z^*Z$ and final projection $Q=ZZ^*$, then $|Z|_\vee=P\vee Q$. For instance, if $Z=\begin{bmatrix} 0&1\\ 0&0\end{bmatrix}\in\bM_2$, then $|Z|_\vee=I_2$.
\end{enumerate}
\end{lemma}

\vskip 5pt
\begin{proof} (a) and (b) follow at once from Definition~\ref{defmax}. (c) follows from Remark~\ref{remOlson}, and $\||Z|_\vee\|_\infty=\min\{t: E_{|Z|}(t)\vee E_{|Z^*|}(t)=0\}=\max\{\||Z|\|_\infty,\||Z^*|\|_\infty\}$. (d) The range of $|Z|_\vee$ is that of $E_{|Z|_\vee}(0)=E_{|Z|}(0)\vee E_{|Z^*|}(0)$, and $\ran|Z|=\ran Z^*$, $\ran|Z^*|=\ran Z$. (e) Here $|Z|=P$ and $|Z^*|=Q$, so that $E_{|Z|}(t)\vee E_{|Z^*|}(t)=P\vee Q$ for $0\le t<1$ and $0$ for $t\ge 1$; apply \eqref{eq:joinmeet}.
\end{proof}

\vskip 5pt
The next proposition is a direct consequence of Theorem~\ref{thmGrassmann}. It shows that $|Z|_\vee$ cannot be much larger than $|Z|$ and $|Z^*|$.

\vskip 5pt
\begin{prop}\label{propeig} Let $Z\in\bM_d$ with singular values $s_1\ge\cdots\ge s_d$. The eigenvalues of $|Z|_\vee$, counted with multiplicities, form a sub-multiset of $\{s_1,s_1,s_2,s_2,\ldots,s_d,s_d\}$. Consequently:
\begin{enumerate}
\item[(i)] $\lambda_j(|Z|_\vee)\le s_{\lceil j/2\rceil}(Z)$ for $j=1,\ldots,d$;
\item[(ii)] $\||Z|_\vee\|_{(k)}\le\|Z\|_{(\lceil k/2\rceil)}+\|Z\|_{(\lfloor k/2\rfloor)}\le 2\|Z\|_{(k)}$ for $k=1,\ldots,d$, with $\|Z\|_{(0)}=0$; hence $\||Z|_\vee\|\le 2\|Z\|$ for every symmetric norm;
\item[(iii)] $\Tr|Z|_\vee=2\|Z\|_1-\Tr|Z|\wedge|Z^*|$.
\end{enumerate}
\end{prop}

\vskip 5pt
\begin{proof} By Theorem~\ref{thmGrassmann}, $|Z|_\vee\oplus(|Z|\wedge|Z^*|)$ is unitarily equivalent to $|Z|\oplus|Z^*|$, whose eigenvalues are $s_1,s_1,\ldots,s_d,s_d$. The $j$-th largest element of a sub-multiset is at most the $j$-th largest element of the multiset, which gives (i); (ii) follows by summation, and (iii) by taking traces.
\end{proof}

\vskip 5pt
\begin{rem}\label{remeig} The $2\times 2$ example $Z$ of Lemma~\ref{lembasic}(e) shows that (i) and (ii) are sharp: $\lambda_2(|Z|_\vee)=1=s_1(Z)$ and $\||Z|_\vee\|_1=2\|Z\|_1$. The inequality $\||Z|_\vee\|\le 2\|Z\|$ can also be derived without Theorem~\ref{thmGrassmann}: for $X\in\bM_d^+$, \eqref{eq:layer} gives
$$
\|X\|_{(k)}=\int_0^\infty\min\{k,\rank E_X(t)\}\,dt,
$$
and $\rank(P\vee Q)\le\rank P+\rank Q$ for projections $P,Q$.
\end{rem}

\vskip 5pt
Each of the three moduli is adapted to one Schatten norm: since $\Tr|Z|^p=\Tr|Z^*|^p$, we have $\||Z|_\sym\|_1=\|Z\|_1$ and $\||Z|_\qsym\|_2=\|Z\|_2$, and $\||Z|_\vee\|_\infty=\|Z\|_\infty$ by Lemma~\ref{lembasic}(c).

We now compare $|Z|_\vee$ with $|Z|_\sym$. We have seen in the introduction that $|Z|_\sym\le|Z|_\vee$; in the reverse direction, Corollary~\ref{corwmaj} yields the following norm comparison.

\vskip 5pt
\begin{cor}\label{corsym} Let $Z\in\bM_d$. Then $|Z|_\sym\le|Z|_\vee$ and $|Z|_\vee\prec_w2|Z|_\sym$. Hence, for every symmetric norm,
$$
\||Z|_\sym\|\le\||Z|_\vee\|\le 2\||Z|_\sym\|.
$$
The constant $2$ is optimal for the trace norm.
\end{cor}

\vskip 5pt
\begin{proof} Apply Corollary~\ref{corwmaj} with $A=|Z|$ and $B=|Z^*|$. For the $2\times 2$ matrix $Z$ of Lemma~\ref{lembasic}(e), $|Z|_\sym=I_2/2$ and $|Z|_\vee=I_2$.
\end{proof}

\vskip 5pt
\begin{rem}\label{remsymnotop} The weak majorization $|Z|_\vee\prec_w2|Z|_\sym$ of Corollary~\ref{corsym} does not extend to an operator inequality, nor to an inequality between eigenvalues, nor even to a weak log-majorization, whatever the constant. For $0<\theta<\pi/2$, let
$$
Z=\begin{bmatrix}\cos\theta&\sin\theta\\ 0&0\end{bmatrix}=e_1v^*,\qquad v=\begin{bmatrix}\cos\theta\\ \sin\theta\end{bmatrix}.
$$
Then $Z$ is a partial isometry with $|Z|=vv^*$ and $|Z^*|=e_1e_1^*$, so that $|Z|_\vee=I_2$ by Lemma~\ref{lembasic}(e), whereas $2|Z|_\sym=e_1e_1^*+vv^*$ has trace $2$ and determinant $\sin^2\theta$; its eigenvalues are $1\pm\cos\theta$. For $\theta=\pi/4$, $\det(2|Z|_\sym-|Z|_\vee)=-1/2$, so that $|Z|_\vee\not\le2|Z|_\sym$. For every $c>0$, $\det(c|Z|_\sym)=c^2\sin^2\theta/4<1=\det|Z|_\vee$ for $\theta$ small enough; hence the inequalities $\lambda_j(|Z|_\vee)\le c\lambda_j(|Z|_\sym)$, $j=1,2$, cannot both hold, and $|Z|_\vee\prec_{w\log}c|Z|_\sym$ fails as well. This is in contrast with the weak log-majorization of Theorem~\ref{thmhybrid}.
\end{rem}

\vskip 5pt
Finally, the maximal modulus admits a polar decomposition, a key tool in \cite{BLhybrid}, where it is proved by a limit argument based on Kato's formula. We give a short direct proof.

\vskip 5pt
\begin{lemma}[{\cite[Lemma~3.3]{BLhybrid}}]\label{lempolar} Let $A\in\bM_d$. Then
$$
\begin{bmatrix} |A|_\vee & A\\ A^* & |A|_\vee\end{bmatrix}\ge 0.
$$
Equivalently, $A=|A|_\vee^{1/2}K|A|_\vee^{1/2}$ for some contraction $K\in\bM_d$.
\end{lemma}

\vskip 5pt
\begin{proof} Let $A=U|A|$ be a polar decomposition with $U$ unitary, so that $|A^*|=U|A|U^*$ and $A=|A^*|^{1/2}U|A|^{1/2}$. By the Cauchy--Schwarz inequality, for all $x,y\in\bC^d$,
$$
|\langle x,Ay\rangle|^2=\left|\left\langle|A^*|^{1/2}x,U|A|^{1/2}y\right\rangle\right|^2\le\langle x,|A^*|x\rangle\langle y,|A|y\rangle,
$$
that is, $\begin{bmatrix} |A^*| & A\\ A^* & |A|\end{bmatrix}\ge 0$. By Lemma~\ref{lembasic}(c), $|A^*|\le|A|_\vee$ and $|A|\le|A|_\vee$, which proves the block inequality. The equivalence with the factorization is standard \cite[Chapter~1]{Bhatia}.
\end{proof}

\vskip 5pt
\begin{rem}[Historical notes]\label{remhist} The spectral order was introduced by Olson \cite{Olson} for the selfadjoint operators of a von Neumann algebra, which form a conditionally complete lattice for this order \cite[Theorem~1]{Olson}. In Proposition~\ref{propOlson}, the equivalence (i)$\Leftrightarrow$(iii) is \cite[Theorem~3]{Olson}, and (i)$\Leftrightarrow$(ii) for continuous functions is \cite[Corollary~1]{Olson}. Olson's proof of (iii)$\Rightarrow$(i) relies on the description, due to Lengyel and Stone \cite{LS}, of the spectral subspace of $A$ for $[0,t]$ as the set of vectors $x$ such that $\|A^nx\|\le t^n\|x\|$ for all $n\ge 1$. A new proof of (iii)$\Rightarrow$(i), which does not use the spectral subspaces and works in infinite dimension, is given in \cite[Proposition~3.1]{BLavg}. The limit formula of Theorem~\ref{thmKato} is due to Kato \cite{Kato}, and its counterpart for the infimum to Ando \cite[Lemma~6.15]{Ando}.
\end{rem}

\section{Strong triangle inequalities for the maximal modulus}\label{sec:matrix}

\noindent
Throughout this section, $A_1,\ldots,A_m\in\bM_d$, and we set
$$
S=\sum_{k=1}^mA_k,\qquad T=\sum_{k=1}^m|A_k|_\vee .
$$
Our starting point is the hybrid triangle inequality of \cite{BLhybrid}, where $\prec_{w\log}$ denotes the weak log-majorization of the eigenvalues. A new proof of its norm inequality, which also works in $B(\mathcal{H})$, is given in Section~\ref{sec:inf}; see Theorem~\ref{thmSTIinf}(i) and Remark~\ref{remSTIinf}(b).

\vskip 5pt
\begin{thm}[{\cite[Corollary~3.6]{BLhybrid}}]\label{thmhybrid} $|S|\prec_{w\log}T$. Consequently, $\|S\|\le\|T\|$ for every symmetric norm.
\end{thm}

\subsection{Schatten norms}\label{subsec:schatten}

\leavevmode\vskip 5pt
\begin{thm}\label{thmSchatten} Let $1\le p\le\infty$ and $A_1,\ldots,A_m\in\bM_d$. Then
$$
\left\|\left|\sum_{k=1}^m A_k\right|_{\vee} \right\|_p\le 2^{1/p}\left\|\sum_{k=1}^m \left|A_k\right|_{\vee}\right\|_p .
$$
The constant $2^{1/p}$ is optimal, already for $d=2$ and $m=2$. In particular, the best constants are $1$ for the operator norm, $\sqrt2$ for the Hilbert--Schmidt norm and $2$ for the trace norm.
\end{thm}

\vskip 5pt
\begin{proof} For $p=\infty$, $\||S|_\vee\|_\infty=\|S\|_\infty\le\|T\|_\infty$ by Lemma~\ref{lembasic}(c) and Theorem~\ref{thmhybrid}. For $p<\infty$, by Proposition~\ref{propeig}, the eigenvalues of $|S|_\vee$ form a sub-multiset of $\{s_1,s_1,\allowbreak s_2,s_2,\ldots\}$, where $s_j=s_j(S)$, so that
$$
\||S|_\vee\|_p^p\le 2\sum_js_j^p=2\|S\|_p^p\le 2\|T\|_p^p
$$
by Theorem~\ref{thmhybrid}.

For the optimality, let $\varepsilon>0$, $J=\begin{bmatrix} 0&-1\\ 1&0\end{bmatrix}$, $A_1=E_{11}$ and $A_2=\varepsilon J$. These two matrices are normal, so that $|A_1|_\vee=E_{11}$ and $|A_2|_\vee=\varepsilon I$ by Lemma~\ref{lembasic}(b), and $T=E_{11}+\varepsilon I$. On the other hand,
$$
S=\begin{bmatrix} 1&-\varepsilon\\ \varepsilon&0\end{bmatrix}
$$
is not normal. In $\bM_2$, for a non-normal $S$, $|S|$ and $|S^*|$ have the same eigenvalues $s_1>s_2$ (if $s_1=s_2$, then $S$ is a multiple of a unitary, hence normal) and distinct eigenvectors for $s_1$, so that $E_{|S|}(t)\vee E_{|S^*|}(t)=I$ for $0\le t<s_1$, that is, $|S|_\vee=\|S\|_\infty I$. Since $\|S\|_\infty\ge1$, we get
$$
\frac{\||S|_\vee\|_p}{\|T\|_p}\ge\frac{2^{1/p}}{\left((1+\varepsilon)^p+\varepsilon^p\right)^{1/p}}\longrightarrow 2^{1/p}\qquad(\varepsilon\to0). \qedhere
$$
\end{proof}

\vskip 5pt
\begin{rem}\label{remdiscont} The extremal example lies at a point of discontinuity of $X\mapsto|X|_\vee$: $|A_1+A_2|_\vee=\|A_1+A_2\|_\infty I$ does not tend to $|A_1|_\vee=E_{11}$ as $\varepsilon\to0$, in accordance with Corollary~\ref{corcont}(ii). This is why random numerical searches, which avoid normal matrices, do not detect it: in our first experiments, the largest ratio found for the trace norm in $\bM_2$ was $1$.
\end{rem}

\subsection{All symmetric norms}\label{subsec:allnorms}

\leavevmode\vskip 5pt
\begin{cor}\label{corallnorms} Let $A_1,\ldots,A_m\in\bM_d$. Then, for every symmetric norm,
$$
\left\|\left|\sum_{k=1}^m A_k\right|_{\vee} \right\|\le 2\left\|\sum_{k=1}^m \left|A_k\right|_{\vee}\right\|,
$$
and $2$ is the best constant valid for all symmetric norms, already in $\bM_2$. More precisely, for the Ky Fan norms,
$$
\||S|_\vee\|_{(k)}\le\|T\|_{(\lceil k/2\rceil)}+\|T\|_{(\lfloor k/2\rfloor)},
$$
so that the best constant is $1$ for $k=1$ and $2$ for $k\ge2$ (and $d\ge2$).
\end{cor}

\vskip 5pt
\begin{proof} By Proposition~\ref{propeig}(ii) and Theorem~\ref{thmhybrid},
$$
\||S|_\vee\|_{(k)}\le\|S\|_{(\lceil k/2\rceil)}+\|S\|_{(\lfloor k/2\rfloor)}\le\|T\|_{(\lceil k/2\rceil)}+\|T\|_{(\lfloor k/2\rfloor)}\le2\|T\|_{(k)},
$$
and the Fan dominance principle gives the inequality for all symmetric norms. For the optimality, take the matrices of the proof of Theorem~\ref{thmSchatten}, completed by zero blocks if $d>2$: then $|S|_\vee=\|S\|_\infty I_2\oplus0$ and $T=(E_{11}+\varepsilon I_2)\oplus 0$, so that, for $k\ge2$, $\||S|_\vee\|_{(k)}\ge2$ while $\|T\|_{(k)}=1+2\varepsilon$.
\end{proof}

\vskip 5pt
The weak majorization behind Corollary~\ref{corallnorms} can be written as an operator inequality with an average over a unitary orbit.

\vskip 5pt
\begin{cor}\label{corOrbit} Let $A_1,\ldots,A_m\in\bM_d$. Then there exist unitaries $U_1,\ldots,U_d\in\bM_d$ such that
$$
\left|\sum_{k=1}^mA_k\right|_\vee\le\frac2d\sum_{i=1}^dU_i\left\{\sum_{k=1}^m|A_k|_\vee\right\}U_i^*.
$$
The constant $2$ is optimal for $d\ge2$.
\end{cor}

\vskip 5pt
\begin{proof} By the proof of Corollary~\ref{corallnorms}, $\||S|_\vee\|_{(k)}\le2\|T\|_{(k)}$ for all $k$, that is, $|S|_\vee\prec_w2T$. By \cite[Lemma~2.3]{BLavg}, any weak majorization $A\prec_wB$ in $\bM_d^+$ implies $A\le\frac1d\sum_{i=1}^dU_iBU_i^*$ for some unitaries $U_i$. Conversely, such an inequality implies $\|A\|\le\|B\|$ for all symmetric norms, so that the optimality of $2$ follows from Theorem~\ref{thmSchatten} with $p=1$.
\end{proof}

\vskip 5pt
\begin{rem}\label{remgauge} For a symmetric norm $\|\cdot\|$ on $\bM_d$, with symmetric gauge function $\Phi$, let $c(\|\cdot\|)$ be the best constant in \eqref{eq:STI}. The same arguments give
$$
\frac{\Phi(1,1,0,\ldots,0)}{\Phi(1,0,\ldots,0)}\le c(\|\cdot\|)\le\sup_{s}\frac{\Phi(s_1,s_1,s_2,s_2,\ldots)}{\Phi(s_1,s_2,\ldots,s_d)},
$$
where the supremum is over nonincreasing $s\in\bR_+^d$, $s\neq0$, and only the first $d$ entries of $(s_1,s_1,s_2,s_2,\ldots)$ are kept. Both bounds coincide for the Schatten and Ky Fan norms. Do they coincide for every symmetric norm?
\end{rem}

\section{Weak triangle inequalities}\label{sec:weak}

\noindent
In this section, we consider the weak triangle inequalities
$$
\left\|\left|\sum_{k=1}^m X_k\right|_\star\right\|\le c\sum_{k=1}^m\left\||X_k|_\star\right\|,
$$
that is, by Remark~\ref{remperfectmod}, the constants $\kappa_\infty(N)$ of the quasi-norms $N(Z)=\||Z|_\star\|$. We will use the following observation: for positive $A_1,\ldots,A_m\in\bM_d$, let $A_i^\downarrow$ be the diagonal matrix with diagonal entries $\lambda_1(A_i),\ldots,\lambda_d(A_i)$; then, for every $k$,
\begin{equation}\label{eq:KF}
\sum_{i=1}^m\|A_i\|_{(k)}=\left\|\sum_{i=1}^mA_i^\downarrow\right\|_{(k)},
\end{equation}
since the matrices $A_i^\downarrow$ are diagonal with nonincreasing entries. Hence, if $B\in\bM_d^+$ satisfies $\|B\|_{(k)}\le c\sum_i\|A_i\|_{(k)}$ for $k=1,\ldots,d$, then the Fan dominance principle gives $\|B\|\le c\,\|\sum_iA_i^\downarrow\|\le c\sum_i\|A_i\|$ for every symmetric norm.

\subsection{The symmetric modulus}\label{subsec:weaksym}

\leavevmode\vskip 5pt
\begin{thm}\label{thmweaksym} Let $\|\cdot\|$ be a symmetric norm. Then, for all $X_1,\ldots,X_m\in\bM_d$,
$$
\left\|\left|\sum_{k=1}^m X_k\right|_\sym\right\|\le\sqrt2\sum_{k=1}^m\left\||X_k|_\sym\right\|.
$$
If $d\ge4$, the constant $\sqrt2$ is optimal, already for the operator norm and $m=2$.
\end{thm}

\vskip 5pt
Thus $Z\mapsto\||Z|_\sym\|$ is a semi-perfect quasi-norm on $\bM_d$ with constant $\sqrt2$, and for the operator norm and $d\ge4$, it is perfect: $\kappa_2=\kappa_\infty=\sqrt2$. In contrast with Remark~\ref{remperfectfinite}, this constant does not depend on the dimension.

\vskip 5pt
\begin{proof} The inequality follows from Theorem~\ref{thmBLsym}, since $\|\sum_k|X_k|_\sym\|\le\sum_k\||X_k|_\sym\|$; an independent proof, which extends to operators, is given in Remark~\ref{remweaksym2} and Section~\ref{subsec:symBH}. For the optimality, consider the $4\times4$ matrices
$$
X=\begin{bmatrix}0&1&0&0\\0&0&0&0\\0&0&0&1\\0&0&0&0\end{bmatrix},\qquad
Y=\begin{bmatrix}0&0&1&0\\0&0&0&1\\0&0&0&0\\0&0&0&0\end{bmatrix}.
$$
Then $|X|=\diag(0,1,0,1)$ and $|X^*|=\diag(1,0,1,0)$, so that $|X|_\sym=\frac12I$. Likewise $|Y|=\diag(0,0,1,1)$ and $|Y^*|=\diag(1,1,0,0)$, so that $|Y|_\sym=\frac12I$. Hence $\||X|_\sym\|_\infty+\||Y|_\sym\|_\infty=1$. Now
$$
T=X+Y=\begin{bmatrix}0&1&1&0\\0&0&0&1\\0&0&0&1\\0&0&0&0\end{bmatrix},\quad
T^*T=\begin{bmatrix}0&0&0&0\\0&1&1&0\\0&1&1&0\\0&0&0&2\end{bmatrix},\quad
TT^*=\begin{bmatrix}2&0&0&0\\0&1&1&0\\0&1&1&0\\0&0&0&0\end{bmatrix}.
$$
Since $\begin{bmatrix}1&1\\1&1\end{bmatrix}^{1/2}=\frac1{\sqrt2}\begin{bmatrix}1&1\\1&1\end{bmatrix}$, we get
$$
|T|=\frac1{\sqrt2}\begin{bmatrix}0&0&0&0\\0&1&1&0\\0&1&1&0\\0&0&0&2\end{bmatrix},\qquad
|T^*|=\frac1{\sqrt2}\begin{bmatrix}2&0&0&0\\0&1&1&0\\0&1&1&0\\0&0&0&0\end{bmatrix},\qquad
|T|_\sym=\frac1{\sqrt2}\begin{bmatrix}1&0&0&0\\0&1&1&0\\0&1&1&0\\0&0&0&1\end{bmatrix}.
$$
The eigenvalues of $|T|_\sym$ are $\sqrt2$, $1/\sqrt2$, $1/\sqrt2$ and $0$, so that $\||X+Y|_\sym\|_\infty=\sqrt2=\sqrt2\,(\||X|_\sym\|_\infty+\||Y|_\sym\|_\infty)$. For $d>4$, replace $X,Y$ by $X\oplus0_{d-4}$ and $Y\oplus0_{d-4}$.
\end{proof}

\vskip 5pt
\begin{rem}\label{remsmalldim} In smaller dimensions, the best constant seems to be smaller. For the operator norm and $d=2$, let
$$
X=\begin{bmatrix}0&10\\0&0\end{bmatrix},\qquad Y=\begin{bmatrix}4&3\\-3&4\end{bmatrix}.
$$
Then $\||X|_\sym\|_\infty=\||Y|_\sym\|_\infty=5$, while $|X+Y|_\sym=\sqrt5\begin{bmatrix}4&1\\1&4\end{bmatrix}$ has norm $5\sqrt5$, so that the constant is at least $\sqrt5/2$. For $d=3$, let
$$
X=\begin{bmatrix}0&2&0\\0&0&0\\0&0&-1\end{bmatrix},\qquad
Y=\frac1{16}\begin{bmatrix}15&3&-\sqrt{30}\\-5&15&3\sqrt{30}\\3\sqrt{30}&-\sqrt{30}&-14\end{bmatrix};
$$
then $\||X|_\sym\|_\infty=\||Y|_\sym\|_\infty=1$ and $\||X+Y|_\sym\|_\infty=5/2$, so that the constant is at least $5/4$. See Conjecture~\ref{conjsmall}. In $\bM_2$, the trace norm gives the constant $1$, since $\Tr|Z|_\sym=\|Z\|_1$.
\end{rem}

\vskip 5pt
\begin{rem}\label{remkappa} The example in the proof of Theorem~\ref{thmweaksym} also attains the constant $\sqrt2$ in the strong inequality of Theorem~\ref{thmBLsym}, since there $|X|_\sym=|Y|_\sym=\frac12I$. For $d=3$, the two constants seem to differ: for the operator norm, the strong constant is $\sqrt2$, by Zhang's example \cite{Zhangjlms}, whereas the weak constant seems to be $5/4$ (Remark~\ref{remsmalldim}).
\end{rem}

\subsection{The quadratic symmetric modulus}\label{subsec:weakqsym}

\leavevmode\vskip 5pt
\begin{lemma}\label{lemQ} For $Z\in\bM_d$, let $W_Z=\frac1{\sqrt2}\begin{bmatrix}Z\\ Z^*\end{bmatrix}\in\bM_{2d,d}$. Then $|Z|_\qsym=|W_Z|$. Consequently, for all $X_1,\ldots,X_m\in\bM_d$ and $k=1,\ldots,d$,
$$
\left\|\left|\sum_{i=1}^m X_i\right|_\qsym\right\|_{(k)}\le\sum_{i=1}^m\left\||X_i|_\qsym\right\|_{(k)}.
$$
\end{lemma}

\vskip 5pt
\begin{proof} We have $W_Z^*W_Z=(Z^*Z+ZZ^*)/2=|Z|_\qsym^2$, hence $|W_Z|=|Z|_\qsym$, and the eigenvalues of $|Z|_\qsym$ are the singular values of $W_Z$. Since the map $Z\mapsto W_Z$ is additive and the Ky Fan $k$-norm is a norm on $\bM_{2d,d}$, the inequality follows.
\end{proof}

\vskip 5pt
\begin{prop}\label{propweakqsym} For every symmetric norm and all $X_1,\ldots,X_m\in\bM_d$,
$$
\left\|\left|\sum_{i=1}^m X_i\right|_\qsym\right\|\le\sum_{i=1}^m\left\||X_i|_\qsym\right\|.
$$
That is, $Z\mapsto\||Z|_\qsym\|$ is a norm on $\bM_d$.
\end{prop}

\vskip 5pt
\begin{proof} Combine Lemma~\ref{lemQ} with \eqref{eq:KF} and the Fan dominance principle.
\end{proof}

\vskip 5pt
Proposition~\ref{propweakqsym} is also a direct consequence of Zhang's unitary orbit inequality \cite{Zhangtriang}, $|A+B|_\qsym\le U|A|_\qsym U^*+V|B|_\qsym V^*$ for some unitaries $U,V$. Our simple proof also works in $B(\mathcal{H})$ (Section~\ref{subsec:symBH}). The quadratic modulus also yields a second proof of Theorem~\ref{thmweaksym}.

\vskip 5pt
\begin{lemma}\label{lemQS} For every $Z\in\bM_d$ and every symmetric norm, $\||Z|_\qsym\|\le\sqrt2\,\||Z|_\sym\|$.
\end{lemma}

\vskip 5pt
\begin{proof} This inequality, with the same proof, is contained in Zhang's paper \cite{Zhangjlms}, where the constant $\sqrt2$ is also shown to be optimal; we include the short argument for completeness. By the subadditivity inequality $\|f(A+B)\|\le\|f(A)+f(B)\|$, valid for all $A,B\in\bM_d^+$, all symmetric norms and all nonnegative concave functions $f$ on $[0,\infty)$ \cite{AZ,BU}, applied to $f(t)=t^{1/2}$, $A=|Z|^2$ and $B=|Z^*|^2$, we get $\|(|Z|^2+|Z^*|^2)^{1/2}\|\le\||Z|+|Z^*|\|$, that is, $\sqrt2\,\||Z|_\qsym\|\le2\,\||Z|_\sym\|$.
\end{proof}

\vskip 5pt
\begin{rem}\label{remweaksym2} Let $X_1,\ldots,X_m\in\bM_d$ and $T=\sum_iX_i$. Since $|T|_\sym\le|T|_\qsym$, Lemmas~\ref{lemQ} and \ref{lemQS} give, for every $k$,
$$
\||T|_\sym\|_{(k)}\le\||T|_\qsym\|_{(k)}\le\sum_i\||X_i|_\qsym\|_{(k)}\le\sqrt2\sum_i\||X_i|_\sym\|_{(k)},
$$
and \eqref{eq:KF} with the Fan dominance principle yields the inequality of Theorem~\ref{thmweaksym}, independently of Theorem~\ref{thmBLsym}.
\end{rem}

\subsection{The maximal modulus}\label{subsec:orbit}

\noindent
In \cite[Question~3.11]{BLavg}, it was asked whether there exists a constant $c_\vee(d)$ such that, for all $A,B\in\bM_d$, there exist unitaries $U,V\in\bM_d$ such that
\begin{equation}\label{eq:orbit}
|A+B|_\vee\le c_\vee(d)\left(U|A|_\vee U^*+V|B|_\vee V^*\right),
\end{equation}
and it was conjectured that one may take $c_\vee(d)=1$ \cite[Conjecture~3.12]{BLavg}, an analogue of Zhang's theorem for the quadratic symmetric modulus \cite{Zhangtriang}. As first noticed by Colbrook \cite{Colbrook}, this conjecture does not hold. In fact, the answer to the question is negative.

\vskip 5pt
\begin{prop}\label{propnoorbit} Let $d\ge2$. There is no constant $c_\vee(d)$ such that \eqref{eq:orbit} holds for all $A,B\in\bM_d$.
\end{prop}

\vskip 5pt
\begin{proof} Let $c>0$, and take $A$ and $B$ as in the proof of Theorem~\ref{thmSchatten}, completed by zero blocks if $d>2$: $A=E_{11}\oplus0$ and $B=\varepsilon J\oplus0$, so that $|A+B|_\vee=\|A+B\|_\infty I_2\oplus0$ has two eigenvalues $\ge1$. For all unitaries $U,V$, the matrix $U|A|_\vee U^*$ has rank one and $\|V|B|_\vee V^*\|_\infty=\varepsilon$, so that, by Weyl's inequalities, the second eigenvalue of $c\left(U|A|_\vee U^*+V|B|_\vee V^*\right)$ is at most $c\varepsilon$. Thus \eqref{eq:orbit} with $c_\vee(d)=c$ fails as soon as $c\varepsilon<1$.
\end{proof}

\vskip 5pt
In contrast, by Corollary~\ref{corOrbit}, an average of $d$ unitary conjugates of the sum $2(|A|_\vee+|B|_\vee)$ always dominates $|A+B|_\vee$. Conjecture~3.12 of \cite{BLavg} would also imply the weak triangle inequality $\||A+B|_\vee\|\le\||A|_\vee\|+\||B|_\vee\|$ for all symmetric norms. For the Schatten norms, the best constant in this weak inequality is the same as in the strong one.

\vskip 5pt
\begin{cor}\label{corweak} Let $1\le p\le\infty$. Then
$$
\left\|\left|\sum_{k=1}^m A_k\right|_{\vee} \right\|_p\le 2^{1/p}\sum_{k=1}^m \left\|\left|A_k\right|_{\vee}\right\|_p ,
$$
and the constant $2^{1/p}$ is optimal, already for $d=2$ and $m=2$.
\end{cor}

\vskip 5pt
\begin{proof} By Lemma~\ref{lembasic}(c) and Proposition~\ref{propeig}, $\|Z\|_p\le\||Z|_\vee\|_p\le2^{1/p}\|Z\|_p$ for all $Z\in\bM_d$, so that the inequality follows from the triangle inequality for $\|\cdot\|_p$. For the optimality, with $A_1=E_{11}$ and $A_2=\varepsilon J$ as in the proof of Theorem~\ref{thmSchatten}, we have $\||A_1|_\vee\|_p=1$, $\||A_2|_\vee\|_p=\|\varepsilon I\|_p=2^{1/p}\varepsilon$ and $\||A_1+A_2|_\vee\|_p=2^{1/p}\|A_1+A_2\|_\infty\ge2^{1/p}$, so that the ratio is at least $2^{1/p}/(1+2^{1/p}\varepsilon)\to2^{1/p}$ as $\varepsilon\to0$.
\end{proof}

\vskip 5pt
\begin{rem}\label{remorbit} By Proposition~\ref{propeig}(ii) and Lemma~\ref{lembasic}(c),
$$
\left\|\left|\sum_kA_k\right|_\vee\right\|\le2\left\|\sum_kA_k\right\|\le2\sum_k\||A_k|_\vee\|,
$$
so that the best constant in the weak triangle inequality for the maximal modulus is at most $2$ for every symmetric norm. It is $1$ for the operator norm, and the example of Corollary~\ref{corweak} shows that it is $2$ for the Ky Fan $k$-norms, $k\ge2$; it is also $2$ for all symmetric norms, by the case $p=1$ of Corollary~\ref{corweak}. As in Remark~\ref{remgauge}, it would be interesting to express it for every symmetric norm in terms of the gauge function. Finally, we do not know whether the supremum $2^{1/p}$ in Theorem~\ref{thmSchatten} and Corollary~\ref{corweak} is attained.
\end{rem}

\vskip 5pt
\begin{rem}\label{remperfect} By Proposition~\ref{propperfect}, a quasi-norm $N$ with $\nu\le N\le c\,\nu$ for some norm $\nu$ is semi-perfect with constant $c$. Hence $Z\mapsto\||Z|_\vee\|_p$ is a semi-perfect quasi-norm with constant $2^{1/p}$, on $\bM_d$ by the proof of Corollary~\ref{corweak}, and on $\trS_p$ by the proof of Theorem~\ref{thmSTIinf}(iv), since $|Z|\le|Z|_\vee$ still holds; by Proposition~\ref{propeig}(ii), $Z\mapsto\||Z|_\vee\|$ is semi-perfect with constant $2$ for every symmetric norm. The point of Corollary~\ref{corweak} is that the constant $2^{1/p}$ is already optimal for two summands: $Z\mapsto\||Z|_\vee\|_p$ is a perfect quasi-norm, on $\bM_d$ for $d\ge2$ and on $\trS_p$, and its constant coincides with the best constant in the strong inequality. By Remark~\ref{remorbit}, $Z\mapsto\||Z|_\vee\|_{(k)}$ is likewise perfect with constant $2$ for $k\ge2$.
\end{rem}

\subsection{The Hilbert--Schmidt norm and the symmetric modulus}\label{subsec:HS}

Let $c_2(d)$ be the best constant $c$ in
$$
\||X+Y|_\sym\|_2\le c\left(\||X|_\sym\|_2+\||Y|_\sym\|_2\right)\qquad(X,Y\in\bM_d).
$$
It is nondecreasing in $d$, since $|Z\oplus0|_\sym=|Z|_\sym\oplus0$, and $c_2(d)\le\sqrt2$ by Theorem~\ref{thmweaksym}.

\vskip 5pt
\begin{prop}\label{propHS} For every $Z\in\bM_d$,
$$
\||Z|_\sym\|_2^2=\frac{\|Z\|_2^2+\Tr|Z|\,|Z^*|}{2},\qquad\text{hence}\qquad\frac{\|Z\|_2}{\sqrt2}\le\||Z|_\sym\|_2\le\|Z\|_2 .
$$
Equality holds on the left if and only if $Z^2=0$, and on the right if and only if $Z$ is normal.
\end{prop}

\vskip 5pt
\begin{proof} Expand $\Tr(|Z|+|Z^*|)^2$ and use $\Tr|Z|^2=\Tr|Z^*|^2=\|Z\|_2^2$. Since $|Z|,|Z^*|\ge0$, we have $0\le\Tr|Z||Z^*|\le\||Z|\|_2\||Z^*|\|_2=\|Z\|_2^2$. The trace vanishes if and only if $|Z||Z^*|=0$, that is, $\ran Z\subset\ker Z$, that is, $Z^2=0$. Equality in the Cauchy--Schwarz inequality holds if and only if $|Z|=|Z^*|$, that is, $Z$ is normal.
\end{proof}

\vskip 5pt
The extremal pair of Theorem~\ref{thmweaksym} is not good for the Hilbert--Schmidt norm. For this pair, we have $\||X|_\sym\|_2=1$, $\||Y|_\sym\|_2=1$, and $\||X+Y|_\sym\|_2=\sqrt3$. To approach $\sqrt2$, one would need simultaneously $X^2\approx0$, $Y^2\approx0$ (left equality case), $X+Y$ close to normal (right equality case) and $\|X+Y\|_2\approx\|X\|_2+\|Y\|_2$. The last condition forces $Y$ to be nearly a positive multiple of $X$, and then $X+Y$ is nearly square-zero, not nearly normal. This can be made quantitative, for any number of summands.

\vskip 5pt
\begin{thm}\label{thmHSbound} For all $X_1,\ldots,X_m\in\bM_d$,
$$
\left\|\left|\sum_{k=1}^m X_k\right|_\sym\right\|_2\le\frac{1+\sqrt{10}}{3}\sum_{k=1}^m\left\||X_k|_\sym\right\|_2,\qquad\frac{1+\sqrt{10}}{3}\approx1.3874.
$$
\end{thm}

\vskip 5pt
\begin{proof} By the Araki--Yamagami inequality $\||A|-|B|\|_2\le\sqrt2\|A-B\|_2$ \cite{AY}, applied to $A,B$ and to $A^*,B^*$, the map $Z\mapsto|Z|_\sym$ is $\sqrt2$-Lipschitz for $\|\cdot\|_2$. Normalize so that $\sum_k\||X_k|_\sym\|_2=1$, put $T=\sum_kX_k\ne0$ and $U=T/\|T\|_2$, and use the real inner product $\Ree\Tr(A^*B)$. Write $X_k=a_kU+D_k$ with $a_k\in\bR$ and $D_k\perp U$, and set $d_k=\|D_k\|_2$. Then $\|X_k\|_2^2=a_k^2+d_k^2$ and $\sum_ka_k=\|T\|_2$. On the one hand, by Proposition~\ref{propHS}, $\||T|_\sym\|_2\le\|T\|_2\le A:=\sum_k|a_k|$. On the other hand, $\||T|_\sym\|_2=\|T\|_2\||U|_\sym\|_2\le\sum_k|a_k|\||U|_\sym\|_2$ and, by the Lipschitz property, $|a_k|\||U|_\sym\|_2=\||a_kU|_\sym\|_2\le\||X_k|_\sym\|_2+\sqrt2\,d_k$. Hence
$$
\||T|_\sym\|_2\le\min\{A,\,1+\sqrt2\,D\},\qquad D:=\sum_kd_k .
$$
By Proposition~\ref{propHS} again and Minkowski's inequality,
$$
\sqrt{A^2+D^2}\le\sum_k\sqrt{a_k^2+d_k^2}=\sum_k\|X_k\|_2\le\sqrt2\sum_k\||X_k|_\sym\|_2=\sqrt2 .
$$
Thus $\||T|_\sym\|_2\le\max_{0\le D\le\sqrt2}\min\{\sqrt{2-D^2},1+\sqrt2D\}$. The first function decreases and the second one increases; they meet at $D=(\sqrt5-\sqrt2)/3$, where both are equal to $(1+\sqrt{10})/3$.
\end{proof}

\vskip 5pt
\begin{rem}\label{remrigid} Hence $c_2(d)\le(1+\sqrt{10})/3$ for all $d$, and this bound does not depend on the number of summands. This is in contrast with Lee's inequality: for the Hilbert--Schmidt norm, its sharp constant for $m$ summands, due to Tang and Zhang \cite{TaZ} (see Lin and Zhang \cite{LZ} for $m=2$), is
$$
\left\|\sum_{k=1}^m X_k\right\|_2\le c_L(m)\left\|\sum_{k=1}^m|X_k|\right\|_2,\qquad c_L(m)=\sqrt{\frac{1+\sqrt m}{2}}\longrightarrow\infty .
$$
In particular, $c_L(m)\ge\sqrt2$ as soon as $m\ge9$, whereas the constants $\kappa_\infty$ of the semi-perfect quasi-norms $X\mapsto\||X|_\sym\|$ never exceed $\sqrt2$.
\end{rem}

\section{Infinite dimension}\label{sec:inf}

\noindent
In this section, $\mathcal{H}$ is a separable infinite dimensional Hilbert space. Olson's spectral order and the lattice operations are defined on the Hermitian part of $B(\mathcal{H})$ \cite{Olson}, and for $A,B\in B(\mathcal{H})^+$ we still have
$$
E_{A\vee B}(t)=E_A(t)\vee E_B(t),\qquad A\vee B=\int_0^\infty E_A(t)\vee E_B(t)\,dt,
$$
where $P\vee Q$ is the projection onto the closure of $\ran P+\ran Q$, and the integral is understood in the weak sense. Indeed, with our convention $E_A(t)=\ind_{(t,\infty)}(A)$, the family $t\mapsto E_A(t)\vee E_B(t)$ is nonincreasing and right continuous for the strong operator topology, since suprema commute: $\bigvee_{s>t}\left(E_A(s)\vee E_B(s)\right)=E_A(t)\vee E_B(t)$. Thus $|Z|_\vee=|Z|\vee|Z^*|$ makes sense for every $Z\in B(\mathcal{H})$. Kato's formula, Theorem~\ref{thmKato}, still holds for $A,B\in B(\mathcal{H})^+$, the limit being taken in the strong operator topology: the proof of \cite{BLavg} works verbatim, since a bounded monotone sequence of positive operators converges strongly, products are jointly strongly continuous on bounded sets, and Proposition~\ref{propOlson}, (i)$\Leftrightarrow$(iii), holds in $B(\mathcal{H})$ \cite[Theorem~3]{Olson}. The same argument works in any von Neumann algebra. The limit is not a norm limit in general: for two projections $P,Q$, $((P+Q)/2)^{1/p}\to P\vee Q$, and the convergence is not in norm when $\ran P+\ran Q$ is not closed.

One difference with the matrix case is that $|Z|$ and $|Z^*|$ need not be unitarily equivalent: for the unilateral shift $S$, $|S|=I$ whereas $|S^*|=I-e_0e_0^*$. However, if $Z=V|Z|$ is the polar decomposition of $Z$, then $Q_t(Z)=VP_t(Z)V^*$ for $t>0$, with the notation of Section~\ref{subsec:maxmod}, so that $P_t(Z)$ and $Q_t(Z)$ are still equivalent projections.

\subsection{Strong triangle inequalities in $B(\mathcal{H})$}\label{subsec:STIinf}

The proofs of Section~\ref{sec:matrix} rely on Horn's inequality and on the Grassmann formula of Theorem~\ref{thmGrassmann}, which have no direct meaning in $B(\mathcal{H})$. We replace them by more elementary arguments, which of course also work in $\bM_d$. For $X\in B(\mathcal{H})$, let $s_j(X)=\inf\{\|X-F\|_\infty:\rank F<j\}$ be its $s$-numbers, and $\|X\|_{(k)}=\sum_{j=1}^ks_j(X)$ its Ky Fan $k$-norm, with $\|X\|_{(0)}=0$. We use the two following facts.
\begin{enumerate}
\item[(F1)] $\|X\|_{(k)}=\sup\{|\Tr CX|: C\in B(\mathcal{H}),\ \rank C\le k,\ \|C\|_\infty\le1\}$; see \cite{AB}. In particular, if $X\ge0$, then $\Tr XD\le\|X\|_{(k)}$ for every $D$ with $0\le D\le I$ and $\rank D\le k$.
\item[(F2)] If $X\ge0$, then $s_j(X)>t$ if and only if $\rank E_X(t)\ge j$, for all $t\ge0$ and $j\ge1$. Hence, by the layer cake representation \eqref{eq:layer},
$$
\|X\|_{(k)}=\int_0^\infty\min\{k,\rank E_X(t)\}\,dt,
$$
where ranks may be infinite.
\end{enumerate}
Fact (F2) follows from the min-max principle: if $\rank E_X(t)\ge j$, the unit sphere of a $j$-dimensional subspace of $\ran E_X(t)$ is compact, and $\langle x,Xx\rangle>t$ on it; conversely, every $j$-dimensional subspace meets $\ran(I-E_X(t))$ if $\rank E_X(t)<j$, and $\langle x,Xx\rangle\le t$ there.

The proof of Lemma~\ref{lempolar} works verbatim in $B(\mathcal{H})$, with a partial isometry $U$ in the polar decomposition $A=U|A|$ and with Olson's inequality $|A|,|A^*|\le|A|_\vee$ \cite[Lemma~4]{Olson}: for every $A\in B(\mathcal{H})$, $A=|A|_\vee^{1/2}K|A|_\vee^{1/2}$ for some contraction $K$. As in Section~\ref{sec:matrix}, for $A_1,\ldots,A_m\in B(\mathcal{H})$ we set $S=\sum_kA_k$ and $T=\sum_k|A_k|_\vee$, and for $1\le p<\infty$ we set $\|X\|_p=\infty$ if $X$ is not in the Schatten class $\trS_p$.

\vskip 5pt
\begin{thm}\label{thmSTIinf} Let $A_1,\ldots,A_m\in B(\mathcal{H})$ and $k\ge1$. Then
\begin{enumerate}
\item[(i)] $\|S\|_{(k)}\le\|T\|_{(k)}$;
\item[(ii)] $\||S|_\vee\|_{(k)}\le\|S\|_{(\lceil k/2\rceil)}+\|S\|_{(\lfloor k/2\rfloor)}\le\|T\|_{(\lceil k/2\rceil)}+\|T\|_{(\lfloor k/2\rfloor)}\le 2\|T\|_{(k)}$;
\item[(iii)] $\||S|_\vee\|_\infty\le\|T\|_\infty$ and $\||S|_\vee\|_{\mathrm{ess}}\le\|T\|_{\mathrm{ess}}$;
\item[(iv)] $\||S|_\vee\|_p\le2^{1/p}\|T\|_p$ for $1\le p<\infty$.
\end{enumerate}
The constants $2^{1/p}$ in (iv), and $2$ in (ii) for $k\ge2$, are optimal.
\end{thm}

\vskip 5pt
\begin{proof} (i) Write $A_k=B_k^{1/2}K_kB_k^{1/2}$ with $B_k=|A_k|_\vee$ and $\|K_k\|_\infty\le1$, so that $S=V^*KV$, where $V:\mathcal{H}\to\mathcal{H}^m$, $Vx=(B_1^{1/2}x,\ldots,B_m^{1/2}x)$, and $K=K_1\oplus\cdots\oplus K_m$; note that $V^*V=T$. Let $C$ be a contraction of rank at most $k$, and let $R$ be the range projection of $C$, so that $C=RC$ and $\rank R\le k$. Since $C$ has finite rank, $\Tr CS=\Tr RCV^*KV=\Tr (CV^*)(KVR)$, and the Cauchy--Schwarz inequality for Hilbert--Schmidt operators gives
$$
|\Tr CS|\le\|CV^*\|_2\,\|KVR\|_2\le\left(\Tr TC^*C\right)^{1/2}\left(\Tr RTR\right)^{1/2}\le\|T\|_{(k)},
$$
by (F1), since $C^*C$ and $R$ are positive contractions of rank at most $k$. Taking the supremum over $C$ gives (i), by (F1).

(ii) Let $S=W|S|$ be the polar decomposition of $S$. For $t>0$, $Q_t(S)=WP_t(S)W^*$, so that $P_t(S)$ and $Q_t(S)$ have the same rank $r_t$, and $\rank\left(P_t(S)\vee Q_t(S)\right)\le 2r_t$. Since $\min\{k,2r\}\le\min\{\lceil k/2\rceil,r\}+\min\{\lfloor k/2\rfloor,r\}$ for every $r\in\{0,1,\ldots,\infty\}$, (F2) gives
$$
\||S|_\vee\|_{(k)}=\int_0^\infty\min\{k,\rank(P_t(S)\vee Q_t(S))\}\,dt\le\||S|\|_{(\lceil k/2\rceil)}+\||S|\|_{(\lfloor k/2\rfloor)},
$$
and $\||S|\|_{(j)}=\|S\|_{(j)}$. The second inequality follows from (i), and the last one is obvious.

(iii) The case $k=1$ of (ii) is the first inequality. Since $s_j(X)\downarrow\|X\|_{\mathrm{ess}}$, we have $\|X\|_{\mathrm{ess}}=\lim_{k\to\infty}\|X\|_{(k)}/k$; dividing (ii) by $k$ and letting $k\to\infty$ gives the second one.

(iv) We may assume that $T\in\trS_p$. By (i), $S\in\trS_p$; in particular $S$ is compact, the projections $P_t(S)\vee Q_t(S)$, $t>0$, have finite rank, and $|S|_\vee$ is compact. The proof of (ii) shows that the sequence $(s_j(|S|_\vee))_j$ is weakly majorized by the sequence $(s_1(S),s_1(S),\allowbreak s_2(S),s_2(S),\ldots)$. Since $t\mapsto t^p$ is convex and increasing, this gives $\||S|_\vee\|_p^p\le 2\|S\|_p^p$, and $\|S\|_p\le\|T\|_p$ by (i), for the same reason.

The optimality follows from the $2\times2$ example of Theorem~\ref{thmSchatten}, completed by a zero block.
\end{proof}

\vskip 5pt
\begin{rem}\label{remSTIinf} (a) The constant $1$ in the essential norm inequality is in contrast with the constant $2$ for the trace norm and the Ky Fan norms. It is consistent with $\||Z|_\vee\|_{\mathrm{ess}}=\|Z\|_{\mathrm{ess}}$, which holds since $E_{|Z|_\vee}(t)$ has infinite rank if and only if $E_{|Z|}(t)$ has.

(b) In $\bM_d$, the proof of Theorem~\ref{thmSTIinf} gives new proofs of Theorem~\ref{thmhybrid}, at least of its norm inequality, and of Corollary~\ref{corallnorms}, which avoid Horn's inequality and the Grassmann formula.

(c) By (ii), the inequality $\||S|_\vee\|\le2\|T\|$ holds for every fully symmetric norm on a symmetrically normed ideal of $B(\mathcal{H})$, in particular for all Schatten norms.
\end{rem}

\vskip 5pt
\begin{rem}\label{remvN} The inequalities (ii)--(iv) of Theorem~\ref{thmSTIinf} extend, with essentially the same proofs, to the noncommutative $L^p$-spaces, $1\le p<\infty$, of a semifinite von Neumann algebra $(\mathcal{M},\tau)$, the $s$-numbers being replaced by the generalized singular values $\mu_s$ of Fack and Kosaki \cite{FK}, and ranks by traces. Indeed, for $t>0$, $E_{|S|}(t)$ and $E_{|S^*|}(t)$ are equivalent projections, so that the trace modularity $\tau(P\vee Q)+\tau(P\wedge Q)=\tau(P)+\tau(Q)$, see \cite{Sababheh}, gives $d_{|S|_\vee}(t)\le 2d_{|S|}(t)$, where $d_X(t)=\tau(E_X(t))$. Hence $\mu_s(|S|_\vee)\le\mu_{s/2}(|S|)$ and
$$
\||S|_\vee\|_p^p=\int_0^\infty\mu_s^p(|S|_\vee)\,ds\le\int_0^\infty\mu_{s/2}^p(|S|)\,ds=2\|S\|_p^p .
$$
The inequality $\|S\|_p\le\|T\|_p$ follows as in the proof of (i), from the factorization $S=V^*KV$ and the submajorization $\int_0^u\mu_s(xy)\,ds\le\int_0^u\mu_s(x)\mu_s(y)\,ds$ \cite{FK}. The constant $2^{1/p}$ is optimal as soon as $\mathcal{M}$ is not abelian, by the example of Theorem~\ref{thmSchatten}; if $\mathcal{M}$ is abelian, then $|S|_\vee=|S|$ and the constant is $1$.
\end{rem}

\subsection{The symmetric and quadratic moduli in $B(\mathcal{H})$}\label{subsec:symBH}

Theorem~\ref{thmweaksym} and Proposition~\ref{propweakqsym} extend to operators, at least for the Ky Fan norms.

\vskip 5pt
\begin{thm}\label{thmsymBH} Let $X_1,\ldots,X_m\in B(\mathcal{H})$ and $k\ge1$. Then
$$
\left\|\left|\sum_{j=1}^m X_j\right|_\qsym\right\|_{(k)}\le\sum_{j=1}^m\left\||X_j|_\qsym\right\|_{(k)}
\quad\text{and}\quad
\left\|\left|\sum_{j=1}^m X_j\right|_\sym\right\|_{(k)}\le\sqrt2\sum_{j=1}^m\left\||X_j|_\sym\right\|_{(k)}.
$$
\end{thm}

\vskip 5pt
\begin{proof} We use (F1) and the following standard facts:
\begin{enumerate}
\item[(K1)] if $0\le A\le B$, then $\|A\|_{(k)}\le\|B\|_{(k)}$, by the min-max principle;
\item[(K2)] if $A\ge0$ and $E$ is a projection, then $\|EAE\|_{(k)}\le\|A\|_{(k)}$;
\item[(K3)] $\|\cdot\|_{(k)}$ is lower semicontinuous for the weak operator topology, since, by (F1), it is a supremum of functionals $A\mapsto|\Tr CA|$ with $C$ of finite rank.
\end{enumerate}
Lemma~\ref{lemQ} holds verbatim, with $W_X\in B(\mathcal{H},\mathcal{H}\oplus\mathcal{H})$, which gives the first inequality. The operator concavity of $t\mapsto t^{1/2}$ holds on $B(\mathcal{H})$, so that $|X|_\sym\le|X|_\qsym$, and (K1) gives $\||X|_\sym\|_{(k)}\le\||X|_\qsym\|_{(k)}$. It remains to check Lemma~\ref{lemQS} for the Ky Fan norms in $B(\mathcal{H})$; the second inequality then follows as in Remark~\ref{remweaksym2}. Put $a=|X|$ and $b=|X^*|$, so that $\sqrt2\,|X|_\qsym=(a^2+b^2)^{1/2}$ and $2|X|_\sym=a+b$. Let $(E_\alpha)$ be a net of finite rank projections increasing strongly to $I$, and put $a_\alpha=E_\alpha aE_\alpha$ and $b_\alpha=E_\alpha bE_\alpha$. Applying the matrix inequality $\|(A+B)^{1/2}\|_{(k)}\le\|A^{1/2}+B^{1/2}\|_{(k)}$ \cite{AZ,BU} on the range of $E_\alpha$, with $A=a_\alpha^2$ and $B=b_\alpha^2$, and then (K2), we get
$$
\left\|(a_\alpha^2+b_\alpha^2)^{1/2}\right\|_{(k)}\le\|a_\alpha+b_\alpha\|_{(k)}=\|E_\alpha(a+b)E_\alpha\|_{(k)}\le\|a+b\|_{(k)} .
$$
Since $a_\alpha\to a$ and $b_\alpha\to b$ strongly and boundedly, $a_\alpha^2+b_\alpha^2\to a^2+b^2$ strongly, and so does its square root, since the continuous functional calculus preserves strong convergence on bounded sets. By (K3), $\|(a^2+b^2)^{1/2}\|_{(k)}\le\|a+b\|_{(k)}$, that is, $\||X|_\qsym\|_{(k)}\le\sqrt2\,\||X|_\sym\|_{(k)}$.
\end{proof}

\vskip 5pt
\begin{cor}\label{coresssym} Let $X_1,\ldots,X_m\in B(\mathcal{H})$. Then
$$
\left\|\left|\sum_{j=1}^m X_j\right|_\qsym\right\|_{\mathrm{ess}}\le\sum_{j=1}^m\left\||X_j|_\qsym\right\|_{\mathrm{ess}}
\quad\text{and}\quad
\left\|\left|\sum_{j=1}^m X_j\right|_\sym\right\|_{\mathrm{ess}}\le\sqrt2\sum_{j=1}^m\left\||X_j|_\sym\right\|_{\mathrm{ess}}.
$$
The constant $\sqrt2$ is optimal, already for $m=2$.
\end{cor}

\vskip 5pt
\begin{proof} Divide the inequalities of Theorem~\ref{thmsymBH} by $k$ and let $k\to\infty$, as in the proof of Theorem~\ref{thmSTIinf}(iii). For the optimality, identify $\mathcal{H}$ with $\bC^4\otimes\mathcal{H}$, and replace the matrices $X,Y$ of the proof of Theorem~\ref{thmweaksym} by $X\otimes I$ and $Y\otimes I$. Then $|Z\otimes I|_\sym=|Z|_\sym\otimes I$ for every $Z\in\bM_4$, and $\|A\otimes I\|_{\mathrm{ess}}=\|A\|_\infty$ for every positive $A\in\bM_4$, since all eigenvalues of $A\otimes I$ have infinite multiplicity. Hence the equality case of Theorem~\ref{thmweaksym} carries over to the essential norm.
\end{proof}

\vskip 5pt
\begin{rem}\label{remCstar} Since the quotient map $\pi$ onto the Calkin algebra is a $*$-homomorphism, $\pi(|X|)=|\pi(X)|$ and $\pi(|X^*|)=|\pi(X)^*|$, so that Corollary~\ref{coresssym} says that $x\mapsto\||x|_\sym\|$ is a perfect quasi-norm with constant $\sqrt2$ on the Calkin algebra. More generally, the case $k=1$ of Theorem~\ref{thmsymBH} holds in every C$^*$-algebra $\mathcal{A}$: by the Gelfand--Naimark theorem, $\mathcal{A}$ is a C$^*$-subalgebra of some $B(\mathcal{H})$, and $|x|=(x^*x)^{1/2}$ is the same whether computed in $\mathcal{A}$ or in $B(\mathcal{H})$.
\end{rem}

\vskip 5pt
\begin{rem}\label{remcompression} One cannot simply apply Theorem~\ref{thmweaksym} to the compressions $E_\alpha X_jE_\alpha$ and let $\alpha\to\infty$: the inequality $\||EXE|_\sym\|\le\||X|_\sym\|$ fails in general for a projection $E$, even for the operator norm. For instance, let
$$
X=\begin{bmatrix}1&1&1\\0&1&0\\0&-1&0\end{bmatrix},\qquad E=\begin{bmatrix}1&0&0\\0&1&0\\0&0&0\end{bmatrix},\qquad EXE=\begin{bmatrix}1&1\\0&1\end{bmatrix}\oplus0 .
$$
Then
$$
|X|=\frac13\begin{bmatrix}2&1&2\\1&5&1\\2&1&2\end{bmatrix},\qquad
|X^*|=\frac13\begin{bmatrix}5&1&-1\\1&2&-2\\-1&-2&2\end{bmatrix},\qquad
|X|_\sym=\frac16\begin{bmatrix}7&2&1\\2&7&-1\\1&-1&4\end{bmatrix},
$$
and $|X|_\sym$ has eigenvalues $\frac12$, $1$, $\frac32$, so that $\||X|_\sym\|_\infty=\frac32$. On the other hand, for $B=\begin{bmatrix}1&1\\0&1\end{bmatrix}$, we have $|B|_\sym=\frac1{2\sqrt5}\begin{bmatrix}5&2\\2&5\end{bmatrix}$, so that $\||EXE|_\sym\|_\infty=\frac7{2\sqrt5}\approx1.565>\frac32$. This is why, in the proof of Theorem~\ref{thmsymBH}, the compressions are applied only to the positive operators $|X|$ and $|X^*|$, where they are harmless by (K2).
\end{rem}

\section{Inclusion and continuity properties}\label{sec:inclcont}

\noindent
This section and the next one are complements. Here we gather properties of the moduli which are not needed for the triangle inequalities of Sections~\ref{sec:matrix}--\ref{sec:inf}: inclusions between the images of the unit ball under the moduli $|Z|_p$, and the continuity of $Z\mapsto|Z|_\vee$, in $\bM_d$ and in $B(\mathcal{H})$.

\subsection{Images of the unit ball}\label{subsec:incl}

The inequalities $|Z|_\sym\le|Z|_\qsym\le|Z|_\vee$ seen in the introduction improve when passing to squares, which has a simple geometric meaning. The first inclusion below is \cite[Proposition~3.2]{BLhybrid}.

\vskip 5pt
\begin{prop}\label{propball} Let $Z\in\bM_d$ and let $\trU$ be the unit ball of $\bC^d$. Then
$$
|Z|_\sym^2\le|Z|_\qsym^2\le|Z|_\vee^2,
$$
equivalently,
$$
|Z|_\sym(\trU)\subset|Z|_\qsym(\trU)\subset|Z|_\vee(\trU).
$$
Moreover, $|Z|(\trU)\subset|Z|_\vee(\trU)$ and $|Z^*|(\trU)\subset|Z|_\vee(\trU)$.
\end{prop}

\vskip 5pt
\begin{proof} The first inequality is the operator convexity of $t\mapsto t^2$: $\left((|Z|+|Z^*|)/2\right)^2\le(|Z|^2+|Z^*|^2)/2$. The second one and the last assertion follow from $|Z|^2\le|Z|_\vee^2$ and $|Z^*|^2\le|Z|_\vee^2$ (Lemma~\ref{lembasic}(c)). It remains to recall the following equivalence \cite{BLhybrid}: for $A,B\in\bM_d^+$,
$$
A^2\le B^2\iff A(\trU)\subset B(\trU).
$$
Each side ensures that $\ran A\subset\ran B$; restricting to $\ran B$, we may assume that $B$ is invertible. Then $A^2\le B^2$ if and only if $B^{-1}A^2B^{-1}\le I$, that is, $\|B^{-1}A\|_\infty\le 1$, that is, $B^{-1}A(\trU)\subset\trU$, equivalently $A(\trU)\subset B(\trU)$.
\end{proof}

\vskip 5pt
Since $t\mapsto t^{1/2}$ is operator monotone whereas $t\mapsto t^2$ is not, Proposition~\ref{propball} is stronger than the inequalities $|Z|_\sym\le|Z|_\qsym\le|Z|_\vee$.

\vskip 5pt
\begin{rem}\label{remball} More generally, for the power moduli, $|Z|_p(\trU)\subset|Z|_q(\trU)$ whenever $1\le p\le q\le\infty$ and $q\ge 2$. If $q\le 2p$ and $q<\infty$, the operator convexity of $t\mapsto t^{q/p}$ gives $|Z|_p^q\le|Z|_q^q$, and the operator monotonicity of $t\mapsto t^{2/q}$ gives $|Z|_p^2\le|Z|_q^2$. For $p\ge 2$, $|Z|_p^p\le|Z|_\vee^p$ by Lemma~\ref{lembasic}(c), hence $|Z|_p^2\le|Z|_\vee^2$. The general case follows by chaining these inclusions. The condition $q\ge2$ is not needed in $\bM_2$ (Proposition~\ref{propdim2}), but it cannot be dropped in $\bM_3$ (Proposition~\ref{propdim3}).
\end{rem}

\vskip 5pt
In dimension $2$, the power moduli are as well ordered as possible.

\vskip 5pt
\begin{prop}\label{propdim2} Let $Z\in\bM_2$. The moduli $|Z|_p$, $1\le p\le\infty$, commute with each other, and $|Z|_p\preceq|Z|_q$ whenever $1\le p\le q\le\infty$. In particular, $|Z|_p^r\le|Z|_q^r$ for all $r>0$, and $|Z|_p(\trU)\subset|Z|_q(\trU)$.
\end{prop}

\vskip 5pt
\begin{proof} The matrices $|Z|$ and $|Z^*|$ have the same eigenvalues $a\ge b\ge 0$. If $a=b$, then $Z$ is a multiple of a unitary and $|Z|_p=aI$ for all $p$. If $a>b$, then $|Z|=bI+(a-b)P$ and $|Z^*|=bI+(a-b)Q$ for some projections $P,Q$ of rank one, so that, for $1\le p<\infty$,
$$
\frac{|Z|^p+|Z^*|^p}{2}=b^pI+(a^p-b^p)\,\frac{P+Q}{2}.
$$
Hence all the moduli $|Z|_p$, including $|Z|_\vee$ by Kato's formula, are functions of the single matrix $(P+Q)/2$: an eigenvalue $\mu\in[0,1]$ of $(P+Q)/2$ yields the eigenvalue $\left((1-\mu)b^p+\mu a^p\right)^{1/p}$ of $|Z|_p$, a power mean of $a$ and $b$, which is nondecreasing in $p\in[1,\infty]$. Thus, in an orthonormal basis diagonalizing $(P+Q)/2$, all the moduli $|Z|_p$ are diagonal, with diagonal entries nondecreasing in $p$. Therefore $f(|Z|_p)\le f(|Z|_q)$ for every nondecreasing function $f\ge0$, that is, $|Z|_p\preceq|Z|_q$ by Proposition~\ref{propOlson}. The last assertion follows from $|Z|_p^2\le|Z|_q^2$, as in the proof of Proposition~\ref{propball}.
\end{proof}

\vskip 5pt
In dimension $3$, the situation is different: we will see that the inclusion $|Z|_\sym(\trU)\subset|Z|_{3/2}(\trU)$ may fail, and not even hold up to a constant factor. Let us explain how to construct such matrices. In $\bM_2$, the proof of Proposition~\ref{propdim2} shows that, on the plane where they do not commute, $|Z|$ and $|Z^*|$ are multiples of two rank one projections with the same weight $a-b$. In $\bM_3$, $|Z|$ and $|Z^*|$ are still unitarily equivalent, but their weights may be exchanged with a third direction: if $e$ is a common eigenvector, with $|Z|e=\beta e$ and $|Z^*|e=\alpha e$, it may happen that $|Z|=\alpha P$ and $|Z^*|=\beta Q$ on $e^\perp$, for two rank one projections $P,Q$ and $\alpha\ne\beta$. Assume moreover that the ranges of $P$ and $Q$ are two almost parallel lines. Then a unit vector almost orthogonal to both lines is almost in the kernel of every combination $\lambda P+\mu Q$, $\lambda,\mu>0$; but the eigenvector of the small eigenvalue of $\lambda P+\mu Q$ depends on the ratio $\lambda/\mu$. For the arithmetic mean $X=(\alpha P+\beta Q)/2$ and for $D=(\alpha^qP+\beta^qQ)/2$, this ratio is $\kappa=\alpha/\beta$ and $\kappa^q$, respectively. Consequently, if $x$ is the unit eigenvector of the small eigenvalue of $D$ and $s$ is the sine of the angle between the two lines, then $\|Xx\|$ is of order $s$, whereas $\|D^{1/q}x\|$ is of order $s^{2/q}$, which is much smaller when $q<2$. The next lemma makes this precise.

\vskip 5pt
\begin{lemma}\label{lemalmostparallel} Let $0<s\le1$, $c=\sqrt{1-s^2}$, $0<\alpha\le\beta$ and $\kappa=\alpha/\beta$. Let
$$
P=\begin{bmatrix} 1&0\\ 0&0\end{bmatrix},\qquad Q=\begin{bmatrix} c^2&cs\\ cs&s^2\end{bmatrix}
$$
be the projections onto the lines of $\bR^2$ spanned by $e_1=(1,0)$ and $w=(c,s)$, and put
$$
X=\frac{\alpha P+\beta Q}{2},\qquad D=\frac{\alpha^{3/2}P+\beta^{3/2}Q}{2}.
$$
Then $D$ is invertible and
$$
\left\|D^{-2/3}X\right\|_\infty\ge\frac{1}{2s^{1/3}}\left[(1-\kappa^{1/2})\left(1-\sqrt2\,\kappa^{3/4}-2\kappa^{3/2}s^2\right)-2\kappa^{1/2}s\right].
$$
\end{lemma}

\vskip 5pt
\begin{proof} We write $q=3/2$. For $\lambda,\mu>0$, $\det(\lambda P+\mu Q)=(\lambda+\mu c^2)\mu s^2-\mu^2c^2s^2=\lambda\mu s^2$, so $D$ is invertible. Let $d$ be the smallest eigenvalue of $D$ and $x=(x_1,x_2)$ a corresponding real unit eigenvector, and put $b=\langle w,x\rangle=cx_1+sx_2$, so that $Px=x_1e_1$ and $Qx=b\,w$. Since the largest eigenvalue of $D$ is at least $\Tr D/2$,
$$
d\le\frac{2\det D}{\Tr D}=\frac{\alpha^q\beta^qs^2}{\alpha^q+\beta^q}\le\alpha^qs^2.
$$
From $2d=2\langle x,Dx\rangle=\alpha^qx_1^2+\beta^qb^2$, we get $b^2\le2\kappa^qs^2$. With $w'=(-s,c)$, we have $x=b\,w+b'w'$, where $b'=\langle w',x\rangle$ satisfies $b'^2=1-b^2$, and $x_1=cb-sb'$, so that
$$
|x_1|\ge s\sqrt{1-b^2}-|b|\ge s\left(1-2\kappa^qs^2-\sqrt2\,\kappa^{q/2}\right).
$$
The eigenvalue equation $2Dx=\alpha^qx_1e_1+\beta^qb\,w=2dx$ gives $\beta b\,w=\beta^{1-q}(2dx-\alpha^qx_1e_1)$, hence
$$
2Xx=\alpha x_1e_1+\beta b\,w=\alpha(1-\kappa^{q-1})\,x_1e_1+2d\beta^{1-q}x,
$$
since $\beta^{1-q}\alpha^q=\alpha\kappa^{q-1}$. As $2d\beta^{1-q}\le2\alpha\kappa^{q-1}s^2$, we obtain
$$
\|Xx\|\ge\frac\alpha2\left[(1-\kappa^{q-1})|x_1|-2\kappa^{q-1}s^2\right].
$$
Finally, $\|D^{-1/q}X\|_\infty=\|XD^{-1/q}\|_\infty\ge\|Xx\|/\|D^{1/q}x\|=\|Xx\|/d^{1/q}$ and $d^{1/q}\le\alpha s^{2/q}$, which gives the claim.
\end{proof}

\vskip 5pt
The bracket in Lemma~\ref{lemalmostparallel} tends to $1$ as $\kappa\to0$ and $s\to0$, while $s^{-1/3}\to\infty$. It remains to find matrices realizing the above configuration.

\vskip 5pt
\begin{prop}\label{propdim3} For $n\ge2$, let
$$
Z_n=\begin{bmatrix} 0&n^2-1&0\\ n&0&1\\ 0&n&0\end{bmatrix}\in\bM_3.
$$
Then $|Z_n|_{3/2}$ is invertible. The smallest constant $c_n$ such that
$$
|Z_n|_\sym(\trU)\subset c_n|Z_n|_{3/2}(\trU)
$$
is $c_n=\||Z_n|_{3/2}^{-1}|Z_n|_\sym\|_\infty$, and it satisfies
$$
c_n\ge\left(\frac12-o(1)\right)(n^6+1)^{1/6}=\left(\frac12-o(1)\right)n\qquad(n\to\infty).
$$
Consequently, for $d\ge3$, there is no constant $c$ such that $|Z|_\sym(\trU)\subset c\,|Z|_{3/2}(\trU)$ for all $Z\in\bM_d$.
\end{prop}

\vskip 5pt
\begin{proof} A direct computation gives
$$
|Z_n|^2=\begin{bmatrix} n^2&0&n\\ 0&n^4-n^2+1&0\\ n&0&1\end{bmatrix},\qquad
|Z_n^*|^2=\begin{bmatrix} (n^2-1)^2&0&n(n^2-1)\\ 0&n^2+1&0\\ n(n^2-1)&0&n^2\end{bmatrix}.
$$
Thus $e_2$ is a common eigenvector of $|Z_n|$ and $|Z_n^*|$, with eigenvalues $\beta$ and $\alpha$, and, on the plane $E$ spanned by $e_1$ and $e_3$, $|Z_n|=\alpha P$ and $|Z_n^*|=\beta Q$, where $P=uu^*$ and $Q=ww^*$ with
$$
\alpha=\sqrt{n^2+1},\quad\beta=\sqrt{n^4-n^2+1},\quad u=\frac{ne_1+e_3}{\alpha},\quad w=\frac{(n^2-1)e_1+ne_3}{\beta}.
$$
This is the configuration described before Lemma~\ref{lemalmostparallel}. In the orthonormal basis $(u,u')$ of $E$, where $u'=(-e_1+ne_3)/\alpha$, we have $w=c\,u+s\,u'$ with
$$
c=\frac{n^3}{\alpha\beta},\qquad s=\frac{1}{\alpha\beta}=\frac{1}{\sqrt{n^6+1}},
$$
since $\alpha\beta=\sqrt{n^6+1}$. Hence $|Z_n|_\sym$ and $|Z_n|_{3/2}$ are block diagonal with respect to $\bC e_2\oplus E$, and their blocks on $E$ are, in the basis $(u,u')$, the matrices $X$ and $D^{2/3}$ of Lemma~\ref{lemalmostparallel}. In particular $D$, hence $|Z_n|_{3/2}$, is invertible. For positive $A$ and invertible positive $B$, $A(\trU)\subset cB(\trU)$ if and only if $A^2\le c^2B^2$, that is, $\|B^{-1}A\|_\infty\le c$, which gives the formula for $c_n$, and $c_n\ge\|D^{-2/3}X\|_\infty$. Since $\kappa=\alpha/\beta\to0$ and $s=1/(\alpha\beta)\to0$, Lemma~\ref{lemalmostparallel} gives the lower bound, with $s^{-1/3}=(n^6+1)^{1/6}$. Finally, adding zero blocks gives the case $d\ge3$.
\end{proof}

\vskip 5pt
\begin{rem}\label{remdim3} (a) Numerically, $c_{10}\approx5.43$, $c_{20}\approx12.30$ and $c_{50}\approx34.05$; in particular, for $Z=Z_{10}$, $|Z|_\sym(\trU)$ is not even contained in $5|Z|_{3/2}(\trU)$.

(b) The proofs of Lemma~\ref{lemalmostparallel} and Proposition~\ref{propdim3} work verbatim for every $q\in(1,2)$, with $D=(\alpha^qP+\beta^qQ)/2$: they give
$$
\left\|D^{-1/q}X\right\|_\infty\ge\frac{s^{1-2/q}}{2}\left[(1-\kappa^{q-1})\left(1-\sqrt2\,\kappa^{q/2}-2\kappa^qs^2\right)-2\kappa^{q-1}s\right]
$$
and
$$
\left\||Z_n|_q^{-1}|Z_n|_\sym\right\|_\infty\ge\left(\frac12-o(1)\right)(n^6+1)^{\frac1q-\frac12}\longrightarrow\infty .
$$
Thus, for $d\ge3$ and every $q\in(1,2)$, there is no constant $c$ such that $|Z|_\sym(\trU)\subset c\,|Z|_q(\trU)$ for all $Z\in\bM_d$, in contrast with the case $q\ge2$ (Remark~\ref{remball}) and with $\bM_2$ (Proposition~\ref{propdim2}).

(c) The kernels of $Z_n$ and $Z_n^*$, spanned by $(1,0,-n)$ and $(n,0,1-n^2)$, are almost equal. If the entry $n^2-1$ is replaced by $n^2$, they coincide, the two lines of $E$ coincide ($s=0$), $Z_n$ acts on the orthogonal complement of the common kernel, and Proposition~\ref{propdim2} applies.
\end{rem}

\subsection{Continuity of the maximal modulus in $\bM_d$}\label{subsec:cont}

Unlike $Z\mapsto|Z|_\sym$ and $Z\mapsto|Z|_\qsym$, the map $Z\mapsto|Z|_\vee$ is not continuous on $\bM_d$. We use the notation $P_t(Z)$, $Q_t(Z)$ of Section~\ref{subsec:maxmod}. Since $|Z|$ and $|Z^*|$ are unitarily equivalent, $P_t(Z)$ and $Q_t(Z)$ have the same rank $k$. Two projections $P,Q$ of rank $k$ on $\bC^d$ are said to be in \emph{general position} if
$$
\dim(\ran P\cap\ran Q)=\max\{0,2k-d\},
\quad\text{equivalently}\quad
\rank(P\vee Q)=\min\{2k,d\}.
$$
This is the smallest possible intersection, and it holds for a generic pair. For $C\in\bM_d^+$, we write $N_C(t)=\rank E_C(t)$, so that $\lambda_j(C)>t$ if and only if $N_C(t)\ge j$; in particular $N_{|Z|_\vee}(t)=\rank\bigl(P_t(Z)\vee Q_t(Z)\bigr)$.

\vskip 5pt
\begin{thm}\label{thmcont} Let $Z\in\bM_d$, let $s_1>\cdots>s_r>0$ be the distinct nonzero singular values of $Z$, set $s_{r+1}=0$ and $t_i=(s_i+s_{i+1})/2$, $i=1,\ldots,r$. The map $X\mapsto|X|_\vee$ is continuous at $Z$ if and only if, for $i=1,\ldots,r$, the projections $P_{t_i}(Z)$ and $Q_{t_i}(Z)$ are in general position.
\end{thm}

\vskip 5pt
Since $P_t(Z)$ and $Q_t(Z)$ do not depend on $t$ in each gap $(s_{i+1},s_i)$, and vanish for $t>s_1$, the condition of Theorem~\ref{thmcont} amounts to saying that $P_t(Z)$ and $Q_t(Z)$ are in general position for every $t>0$ which is not a singular value of $Z$. It can be checked by computing $r$ ranks.

\vskip 5pt
\begin{proof} On each gap $(s_{i+1},s_i)$, the projections $P_t(Z)$ and $Q_t(Z)$ do not depend on $t$; call them $P_i=P_{t_i}(Z)$ and $Q_i=Q_{t_i}(Z)$, of rank $k_i$. For $t>s_1$ they vanish.

\emph{Necessity.} Suppose that $P_i,Q_i$ are not in general position, and let $\rho=\rank(P_i\vee Q_i)<\min\{2k_i,d\}$. The set of unitaries $W$ for which $P_i$ and $WQ_iW^*$ are in general position is the complement of the zero set of a real-analytic function on the connected manifold of unitaries (a sum of squares of minors), and it is nonempty. It is therefore dense, so there exist such unitaries $W$ arbitrarily close to $I$. For such a $W$, put $X=WZ$. Then $|X|=|Z|$ and $|X^*|=W|Z^*|W^*$, so that, for $t\in(s_{i+1},s_i)$,
$$
N_{|X|_\vee}(t)=\rank(P_i\vee WQ_iW^*)=\min\{2k_i,d\}\ge\rho+1,
\qquad N_{|Z|_\vee}(t)=\rho .
$$
Hence $\lambda_{\rho+1}(|X|_\vee)\ge s_i$ and $\lambda_{\rho+1}(|Z|_\vee)\le s_{i+1}$. By Weyl's inequality, $\||X|_\vee-|Z|_\vee\|_\infty\ge s_i-s_{i+1}>0$, while $X\to Z$ as $W\to I$.

\emph{Sufficiency.} Fix $\delta>0$ smaller than half of the gaps, and let $J_\delta$ be the set of $t>0$ at distance at least $\delta$ from all $s_i$. Let $X\to Z$. The eigenvalues of $|X|$ and $|X^*|$ eventually lie within $\delta$ of the $s_i$, so that, for $t\in J_\delta$ in the gap $(s_{i+1},s_i)$, $P_t(X)\to P_i$ and $Q_t(X)\to Q_i$, uniformly in $t$. In particular, these projections eventually have rank $k_i$, so that $\rank(P_t(X)\vee Q_t(X))\le\min\{2k_i,d\}=\rank(P_i\vee Q_i)$. By lower semicontinuity of the dimension of a sum of subspaces, equality eventually holds, and then $P_t(X)\vee Q_t(X)\to P_i\vee Q_i$ (the sum of two subspaces depends continuously on them when its dimension is constant). The same holds for $t>s_1+\delta$, where all these projections vanish. By \eqref{eq:joinmeet}, $|X|_\vee=\int_0^\infty P_t(X)\vee Q_t(X)\,dt$; the integrand converges uniformly on $J_\delta$, the complement of $J_\delta$ in $[0,\|Z\|_\infty+1]$ has measure at most $2(r+1)\delta$, and the integrand is bounded by $I$. Hence $\limsup_{X\to Z}\||X|_\vee-|Z|_\vee\|_\infty\le2(r+1)\delta$ for every $\delta$.
\end{proof}

\vskip 5pt
\begin{cor}\label{corcont} \
\begin{enumerate}
\item[(i)] If $Z$ is a scalar multiple of a unitary, then $X\mapsto|X|_\vee$ is continuous at $Z$.
\item[(ii)] If $Z$ is normal but not a scalar multiple of a unitary, then $X\mapsto|X|_\vee$ is not continuous at $Z$.
\item[(iii)] In $\bM_2$, $X\mapsto|X|_\vee$ is continuous at every non-normal $Z$. Hence its discontinuity points in $\bM_2$ are exactly the normal matrices which are not scalar multiples of unitaries.
\end{enumerate}
\end{cor}

\vskip 5pt
\begin{proof} (i) If $Z=cU$ with $c>0$ and $U$ unitary, the only gap is $(0,c)$, where $P=Q=I$, which are in general position. If $c=0$, there is no gap.

(ii) Here $|Z|=|Z^*|$, so that $P_t(Z)=Q_t(Z)$. Since $Z$ has two distinct singular values, some gap has $0<k<d$, and then $\rank(P\vee Q)=k<\min\{2k,d\}$.

(iii) A non-normal $Z\in\bM_2$ has singular values $s_1>s_2$. On $(s_2,s_1)$, $P$ and $Q$ have rank one, and they are different, since otherwise $|Z|$ and $|Z^*|$ would have the same eigenvectors and eigenvalues, so that $Z$ would be normal. Hence $\rank(P\vee Q)=2$. On $(0,s_2)$, if $s_2>0$, $P=Q=I$.
\end{proof}

\vskip 5pt
\begin{rem}\label{remcont} For $d\ge3$, non-normal matrices may or may not be continuity points. Let $B=\begin{bmatrix} 1&1\\ 0&1\end{bmatrix}$, with singular values $\varphi\approx1.618$ and $\varphi^{-1}\approx0.618$, and let $Z=B\oplus\delta$ with $\delta>0$. Let $v,u\in\bC^2$ be the (distinct) top eigenvectors of $|B|$ and $|B^*|$, and $e_3$ the last basis vector.
\begin{itemize}
\item If $\delta<\varphi^{-1}$, then on the gap $(\delta,\varphi^{-1})$ we have $P=Q=$ the projection onto $\bC^2\oplus0$, of rank $2$ in $\bC^3$, so that $\rank(P\vee Q)=2<3$. Hence $X\mapsto|X|_\vee$ is discontinuous at $Z$.
\item If $\varphi^{-1}<\delta<\varphi$, the gaps give: on $(\delta,\varphi)$, the lines $\bC v$ and $\bC u$, in general position; on $(\varphi^{-1},\delta)$, the planes spanned by $v,e_3$ and by $u,e_3$, which meet in the line $\bC e_3$, of the minimal dimension $2\cdot2-3=1$. Hence $X\mapsto|X|_\vee$ is continuous at $Z$.
\end{itemize}
Both conclusions agree with numerical experiments.
\end{rem}

\subsection{Continuity at compact operators}\label{subsec:contcompact}

For a compact $Z$ and $t>0$, the projections $P_t(Z)$ and $Q_t(Z)$ have finite rank $k$ in the infinite dimensional space $\mathcal{H}$, so that the condition of general position, $\rank(P\vee Q)=\min\{2k,d\}$, becomes $\rank(P\vee Q)=2k$, that is, $\ran P\cap\ran Q=\{0\}$.

\vskip 5pt
\begin{thm}\label{thmcontcompact} Let $Z\in B(\mathcal{H})$ be compact. The map $X\mapsto|X|_\vee$, from $B(\mathcal{H})$ into itself with the operator norm, is continuous at $Z$ if and only if
$$
\ran E_{|Z|}(t)\cap\ran E_{|Z^*|}(t)=\{0\}
$$
for every $t>0$. As in Theorem~\ref{thmcont}, it suffices to check this condition at the midpoints $t_i=(s_i+s_{i+1})/2$, where $s_1>s_2>\cdots$ are the distinct nonzero singular values of $Z$ (with $s_{r+1}=0$ if there are only $r$ of them).
\end{thm}

\vskip 5pt
\begin{proof} Since $Z$ is compact, so are $|Z|$, $|Z^*|$ and $|Z|_\vee$: the spectral projections $E_{|Z|_\vee}(t)=P_t(Z)\vee Q_t(Z)$, $t>0$, have finite rank. As before, $P_t(Z)$ and $Q_t(Z)$ do not depend on $t$ in the gap $(s_{i+1},s_i)$; call them $P_i$ and $Q_i$, with ranges $M_i$ and $N_i$.

\emph{Necessity.} Suppose that $M_i\cap N_i$ contains a unit vector $u$. Since $M_i+N_i$ has finite dimension, there is a unit vector $e\perp M_i+N_i$. For $\theta\in(0,\pi/2)$, let $W_\theta$ be the unitary which acts on the plane spanned by $u,e$ as the rotation $u\mapsto\cos\theta\,u+\sin\theta\,e$, $e\mapsto-\sin\theta\,u+\cos\theta\,e$, and as the identity on its orthogonal complement; then $\|W_\theta-I\|_\infty=2\sin(\theta/2)$. Put $X_\theta=W_\theta Z$, so that $|X_\theta|=|Z|$, $|X_\theta^*|=W_\theta|Z^*|W_\theta^*$, and $X_\theta\to Z$ as $\theta\to0$. Write $N_i=\bC u\oplus N_0$; as $N_0\perp u$ and $N_0\perp e$, $W_\theta$ fixes $N_0$, and $W_\theta N_i=\bC(\cos\theta\,u+\sin\theta\,e)\oplus N_0$. Since $u\in M_i$, the subspace $M_i+W_\theta N_i$ contains $M_i+N_0+\bC u=M_i+N_i$ and $e$. Hence, for $t\in(s_{i+1},s_i)$, with $\rho=\rank(P_i\vee Q_i)$,
$$
N_{|X_\theta|_\vee}(t)\ge\rho+1,\qquad N_{|Z|_\vee}(t)=\rho,
$$
so that $\lambda_{\rho+1}(|X_\theta|_\vee)\ge s_i$ and $\lambda_{\rho+1}(|Z|_\vee)\le s_{i+1}$. By Weyl's inequality for compact positive operators, $\||X_\theta|_\vee-|Z|_\vee\|_\infty\ge s_i-s_{i+1}$ for all $\theta$.

\emph{Sufficiency.} Let $\varepsilon>0$, and let $N$ be such that $s_{N+1}<\varepsilon$. Fix $\delta>0$ smaller than half of the gaps between $s_1,\ldots,s_{N+1}$, and let $J_\delta$ be the set of $t>s_{N+1}+\delta$ at distance at least $\delta$ from $s_1,\ldots,s_N$. The spectrum of $|Z|$ above $s_{N+1}$ is $\{s_1,\ldots,s_N\}$, so that every $t\in J_\delta$ is at distance at least $\delta$ from $\sigma(|Z|)$. Let $X\to Z$ in norm. Then $|X|\to|Z|$ and $|X^*|\to|Z^*|$ in norm; once $\||X|-|Z|\|_\infty<\delta/2$, the projection $P_t(X)$ is constant on each of the finitely many intervals of $J_\delta$, and it converges in norm to $P_t(Z)$, uniformly for $t\in J_\delta$, as a Riesz projection; similarly for $Q_t(X)$. In particular $P_t(X)$ and $Q_t(X)$ eventually have the same finite rank as $P_t(Z)$ and $Q_t(Z)$. If two subspaces $M,N$ of finite dimension satisfy $M\cap N=\{0\}$, and $M_k\to M$, $N_k\to N$ with the same dimensions (in the sense of the norm convergence of the projections), then orthonormal bases of $M_k$ and $N_k$ can be chosen to converge to orthonormal bases of $M$ and $N$; their union is eventually linearly independent, and the projection onto $M_k+N_k$ converges to that onto $M+N$, by the Gram--Schmidt process. Therefore $P_t(X)\vee Q_t(X)\to P_t(Z)\vee Q_t(Z)$ uniformly on $J_\delta$, these projections vanishing for $t>\|Z\|_\infty+\delta$. For unit vectors $x,y$, since the difference of two projections has norm at most $1$,
$$
\left|\langle x,(|X|_\vee-|Z|_\vee)y\rangle\right|\le\int_{J_\delta}\left\|P_t(X)\vee Q_t(X)-P_t(Z)\vee Q_t(Z)\right\|_\infty dt+\varepsilon+\delta+2N\delta,
$$
where the last terms bound the measure of the complement of $J_\delta$ in $[0,\|Z\|_\infty+1]$. Hence $\limsup_{X\to Z}\||X|_\vee-|Z|_\vee\|_\infty\le\varepsilon+(2N+1)\delta$, and we let $\delta\to0$, then $\varepsilon\to0$.
\end{proof}

\vskip 5pt
\begin{cor}\label{corcontcompact} \
\begin{enumerate}
\item[(i)] Every nonzero compact normal operator is a point of discontinuity of $X\mapsto|X|_\vee$ on $B(\mathcal{H})$.
\item[(ii)] Let $B\in\bM_2$ be non-normal and invertible, and $Z=B\oplus0\in B(\bC^2\oplus\mathcal{H}')$. Then $X\mapsto|X|_\vee$ is continuous at $B$ in $\bM_2$ (Corollary~\ref{corcont}), but not at $Z$ in $B(\mathcal{H})$.
\end{enumerate}
\end{cor}

\vskip 5pt
\begin{proof} (i) If $Z$ is normal, $|Z|=|Z^*|$, so that $P_t(Z)=Q_t(Z)\ne0$ for $0<t<\|Z\|_\infty$. (ii) On the gap $(0,s_2(B))$, $P_t(Z)=Q_t(Z)$ is the projection onto $\bC^2\oplus0$.
\end{proof}

\vskip 5pt
Corollary~\ref{corcontcompact}(ii) shows that continuity is not preserved by adding a zero direct summand, in contrast with the inequalities considered in this paper. The same phenomenon already appears in $\bM_3$; see Remark~\ref{remcont}.

\vskip 5pt
\begin{rem}\label{remcountablemax} \emph{A countable infimum for the maximal modulus.} Let $N(Z)=\||Z|_\vee\|$, where $\|\cdot\|$ is a symmetric norm on $\bM_d$, or a Ky Fan norm on $\mathcal{K}(\mathcal{H})$. By Theorems~\ref{thmcont} and \ref{thmcontcompact}, $N$ is not continuous, so that Remark~\ref{remcountable} does not apply directly with an arbitrary dense set $D$. Nevertheless, condition \eqref{eq:Ndense} holds for a suitable countable set $D$, so that $\nu$ is still given by the countable infimum \eqref{eq:nucountable}. Classify the finite rank operators $X$ according to the multiplicities $k_1,\ldots,k_r$ of their distinct nonzero singular values $s_1>\cdots>s_r$, and to the ranks $\rho_i$ of $P_i\vee Q_i$, where $P_i$ and $Q_i$ are the values of $E_{|X|}(t)$ and $E_{|X^*|}(t)$ for $t\in(s_{i+1},s_i)$, with $s_{r+1}=0$. There are countably many classes and, by \eqref{eq:joinmeet},
$$
|X|_\vee=\sum_{i=1}^r(s_i-s_{i+1})\,P_i\vee Q_i .
$$
Within a class, the arguments of the sufficiency part of Theorem~\ref{thmcont} show that $s_i$, $P_i$, $Q_i$ and, the rank $\rho_i$ being fixed, $P_i\vee Q_i$ depend continuously on $X$; hence so does $|X|_\vee$. Choose a countable dense subset of each class, and let $D$ be their union. If $Z\in\mathcal{K}(\mathcal{H})$ and $n\ge1$, the truncation $Z_n=Z\,E_{|Z|}(1/n)$ has finite rank, $\opnorm{Z-Z_n}\le1/n$, and $|Z_n|=f_n(|Z|)$, $|Z_n^*|=f_n(|Z^*|)$ with $f_n(t)=t\,\ind_{(1/n,\infty)}(t)$. Since $E_{f_n(A)}(t)=E_A(\max\{t,1/n\})$ for $t\ge0$, \eqref{eq:joinmeet} gives $|Z_n|_\vee=f_n(|Z|_\vee)$, so that $N(Z_n)\le N(Z)$. Approximating $Z_n$ within its class gives \eqref{eq:Ndense}.
\end{rem}

\subsection{The general case in $B(\mathcal{H})$}\label{subsec:contgeneral}

For a non-compact $Z$, the ranks of $P_t(Z)$ and $Q_t(Z)$ may be infinite, together with those of $I-P_t(Z)$ and $I-Q_t(Z)$, and the condition of general position must be formulated without counting dimensions. For projections $P,Q$ of the same finite rank on $\bC^d$, being in general position means that $\ran P\cap\ran Q=\{0\}$ or $\ran P+\ran Q=\bC^d$. This suggests the following definition: two projections $P,Q$ on $\mathcal{H}$, with ranges $M,N$, are in \emph{general position} if
$$
\text{either}\quad M+N=\mathcal{H},\qquad\text{or}\quad M\cap N=\{0\}\ \text{and}\ M+N\ \text{is closed}.
$$
Equivalently, the map $M\oplus N\to\mathcal{H}$, $(m,n)\mapsto m+n$, is either surjective or bounded below. Both properties are stable under small perturbations, which should give the sufficiency part of the following statement.

\vskip 5pt
\begin{ques}\label{quescont} Let $Z\in B(\mathcal{H})$ be such that $\sigma(|Z|)$ is finite. Is $X\mapsto|X|_\vee$ continuous at $Z$ if and only if $P_t(Z)$ and $Q_t(Z)$ are in general position for every $t>0$ which is not in $\sigma(|Z|)$? What is the right statement when $\sigma(|Z|)$ is infinite, in particular when it has positive Lebesgue measure?
\end{ques}

\vskip 5pt
\begin{rem}\label{remcontgeneral} Two cases are delicate. If $M\cap N=\{0\}$ and $M+N$ is dense but not closed, there is no unit vector $e\perp M+N$ to be gained by a small rotation, as in the proof of Theorem~\ref{thmcontcompact}; one should rather lose a direction, by rotating $N$ slightly so that it meets $M$, and control the closure of the new sum. If $\sigma(|Z|)$ has positive Lebesgue measure, the spectral projections $P_t(X)$ do not converge in norm to $P_t(Z)$ for $t\in\sigma(|Z|)$, and the condition should rather be required for almost every $t$; but then the directions gained by a perturbation may depend on $t$, so that the integral of the corresponding jumps need not be large in norm.
\end{rem}

\section{Power moduli and open problems}\label{sec:open}

\noindent
The three moduli $|Z|_\sym$, $|Z|_\qsym$ and $|Z|_\vee$ are the cases $p=1,2,\infty$ of the power moduli $|Z|_p$ of the introduction. We have restricted our attention to them, since the other power moduli seem to behave less regularly. Already the inclusion properties break down for $1<q<2$ (Remark~\ref{remdim3}(b)), and the best constants known for $p=1,2,\infty$ do not follow an obvious pattern (Table~\ref{tab:constants}). In this section, we record what can be said for the other values of $p$. First, a strong triangle inequality holds for every $p$, with a uniform constant.

\vskip 5pt
\begin{prop}\label{propallp} Let $1\le p\le\infty$ and $A_1,\ldots,A_m\in\bM_d$. Then, for every symmetric norm,
$$
\left\|\left|\sum_{k=1}^m A_k\right|_p\right\|\le 2\sqrt2\left\|\sum_{k=1}^m\left|A_k\right|_p\right\|,
$$
and the constant $2\sqrt2$ can be replaced by $2^{5/4}$ if $p\ge2$.
\end{prop}

\vskip 5pt
\begin{proof} Let $S=\sum_kA_k$. Since the power moduli form a nondecreasing family for the usual order, $|S|_p\le|S|_\vee$, and $|S|_\vee\prec_w2|S|_\sym$ by Corollary~\ref{corsym}. By Theorem~\ref{thmBLsym} and the Fan dominance principle, $|S|_\sym\prec_w\sqrt2\sum_k|A_k|_\sym$, and $\sum_k|A_k|_\sym\le\sum_k|A_k|_p$. Hence $|S|_p\prec_w2\sqrt2\sum_k|A_k|_p$. If $p\ge2$, we use instead $|S|_\vee\prec_w2|S|_\sym\le2|S|_\qsym$, Theorem~\ref{thmABqsym}, and $\sum_k|A_k|_\qsym\le\sum_k|A_k|_p$.
\end{proof}

\vskip 5pt
For the trace norm, the strong and the weak triangle inequalities are the same, since $\|\sum_k|A_k|_p\|_1=\sum_k\||A_k|_p\|_1$. The next proposition shows that $p=2$ is a threshold.

\vskip 5pt
\begin{prop}\label{proptrace} For $1\le p\le\infty$, let $\tau_p$ be the best constant $c$ such that
$$
\left\|\left|\sum_{k=1}^m A_k\right|_p\right\|_1\le c\sum_{k=1}^m\left\|\left|A_k\right|_p\right\|_1
$$
for all $m,d\ge1$ and $A_1,\ldots,A_m\in\bM_d$. Then:
\begin{enumerate}
\item[(i)] $1\le\tau_p\le2$;
\item[(ii)] $\tau_1=\tau_2=1$ and $\tau_\infty=2$;
\item[(iii)] $\tau_p>1$ for every $p>2$; more precisely, for every $\eps\in(0,1]$,
$$
\tau_p\ge\frac{1-\eps^2+8^{-1/p}\eps^{2/p}}{1+2\eps};
$$
\item[(iv)] $\tau_p\to2$ as $p\to\infty$.
\end{enumerate}
\end{prop}

\vskip 5pt
\begin{proof} (i) The lower bound is obtained with $m=1$. Let $S=\sum_kA_k$. By the monotonicity of the power moduli, Proposition~\ref{propeig}(ii) with $k=d$, and the inequalities $|A_k|_\sym\le|A_k|_p$,
$$
\Tr|S|_p\le\Tr|S|_\vee\le2\|S\|_1\le2\sum_k\|A_k\|_1=2\sum_k\Tr|A_k|_\sym\le2\sum_k\Tr|A_k|_p.
$$

(ii) Since $\Tr|Z|_\sym=\|Z\|_1$, $\tau_1=1$ is the triangle inequality for $\|\cdot\|_1$. For $p=2$, $\tau_2=1$ is the trace norm case of Proposition~\ref{propweakqsym}. Finally, $\tau_\infty=2$ is the case $p=1$ of Theorem~\ref{thmSchatten}.

(iii) Let $0<\eps\le1$, $A_1=E_{11}$ and $A_2=\eps J$, with $J=\begin{bmatrix} 0&-1\\ 1&0\end{bmatrix}$, as in the proof of Theorem~\ref{thmSchatten}. These matrices are normal, so that $|A_k|_p=|A_k|$, and $\Tr|A_1|_p+\Tr|A_2|_p=1+2\eps$. Let
$$
S=A_1+A_2=\begin{bmatrix} 1&-\eps\\ \eps&0\end{bmatrix},\qquad
S^*S=\begin{bmatrix} 1+\eps^2&-\eps\\ -\eps&\eps^2\end{bmatrix}.
$$
The matrix $S$ is not normal; let $s_1>s_2$ be its singular values, and note that $s_1\ge\|Se_1\|\ge1$. With $D=\diag(1,-1)$, we have $S^*=DSD$, hence $|S^*|=D|S|D$. Let $u=(a,b)$ be a unit eigenvector of $|S|$ for $s_1$; then $Du=(a,-b)$ is a unit eigenvector of $|S^*|$ for $s_1$. As in the proof of Proposition~\ref{propdim2}, the eigenvalues of $|S|_p$ are $\left((1-\mu)s_2^p+\mu s_1^p\right)^{1/p}$, where $\mu$ runs over the eigenvalues $\mu_\pm=(1\pm|\langle u,Du\rangle|)/2$ of the average of the projections onto $\bC u$ and $\bC Du$. Since $|\langle u,Du\rangle|=|a^2-b^2|$, we have $\mu_-=\min\{a^2,b^2\}$ and $\mu_+=1-\mu_-$. Using $s_1\ge1$ and $\mu^{1/p}\ge\mu$ for $\mu\in[0,1]$, we get
$$
\Tr|S|_p\ge s_1\left(\mu_+^{1/p}+\mu_-^{1/p}\right)\ge1-\mu_-+\mu_-^{1/p}.
$$
The eigenvalue equation $(S^*S)u=s_1^2u$, with $s_1^2=\bigl(1+2\eps^2+\sqrt{1+4\eps^2}\bigr)/2$, gives
$$
r:=\left|\frac ba\right|=\frac{s_1^2-1-\eps^2}{\eps}=\frac{2\eps}{1+\sqrt{1+4\eps^2}},
$$
so that $\eps/(1+\eps^2)\le r\le\eps\le1$. Hence $\mu_-=b^2=r^2/(1+r^2)$ satisfies $\eps^2/8\le\mu_-\le\eps^2$, and
$$
\frac{\Tr|S|_p}{\Tr|A_1|_p+\Tr|A_2|_p}\ge\frac{1-\eps^2+8^{-1/p}\eps^{2/p}}{1+2\eps}.
$$
If $p>2$, then $8^{-1/p}\eps^{2/p}>2\eps+\eps^2$ for $\eps$ small enough, since $2/p<1$, and the right-hand side is then larger than $1$.

(iv) Taking $\eps=1/p$ in (iii), the lower bound tends to $2$ as $p\to\infty$; combine with (i).
\end{proof}

\vskip 5pt
\begin{rem}\label{remlsc} For a symmetric norm $\|\cdot\|$ defined on all the spaces $\bM_d$, such as the Schatten and Ky Fan norms, let $c_p(\|\cdot\|)$ and $w_p(\|\cdot\|)$ be the best constants in the strong and weak triangle inequalities for $|\cdot|_p$; thus $1\le w_p(\|\cdot\|)\le c_p(\|\cdot\|)\le2\sqrt2$ by Proposition~\ref{propallp}. The functions $p\mapsto c_p(\|\cdot\|)$ and $p\mapsto w_p(\|\cdot\|)$ are lower semicontinuous on $[1,\infty]$, and so are their suprema over all symmetric norms. Indeed, for fixed $A_1,\ldots,A_m\in\bM_d$, not all zero, the map $p\mapsto|A_k|_p$ is continuous on $[1,\infty)$ by the continuity of the functional calculus, and $|A_k|_p\to|A_k|_\vee$ as $p\to\infty$ by Definition~\ref{defmax}. Hence the ratios
$$
\frac{\left\|\left|\sum_kA_k\right|_p\right\|}{\left\|\sum_k|A_k|_p\right\|}\qquad\text{and}\qquad\frac{\left\|\left|\sum_kA_k\right|_p\right\|}{\sum_k\left\||A_k|_p\right\|}
$$
are continuous functions of $p\in[1,\infty]$, and a supremum of continuous functions is lower semicontinuous. For instance, $\liminf_{p\to1}c_p(\|\cdot\|_\infty)\ge\sqrt2$ and $\liminf_{p\to2}c_p(\|\cdot\|_\infty)\ge2^{1/4}$. Proposition~\ref{proptrace} shows how the trace norm constant reaches $\tau_\infty=2$: it leaves the value $1$ as soon as $p>2$, and tends to $2$.
\end{rem}

\vskip 5pt
\begin{ques}\label{questrace} Is $\tau_p=1$ for $1<p<2$, that is, is $Z\mapsto\Tr|Z|_p$ subadditive? What is the value of $\tau_p$ for $2<p<\infty$?
\end{ques}

\vskip 5pt
\begin{ques}\label{quesop} For the operator norm, the best constants in the strong triangle inequality are $\sqrt2$, $2^{1/4}$ and $1$ for $p=1,2,\infty$, that is, $2^{1/(2p)}$. Is $c_p(\|\cdot\|_\infty)=2^{1/(2p)}$ for every $p\in[1,\infty]$? Numerical experiments with the matrices which show the optimality of the constant in Theorem~\ref{thmABqsym} \cite{AB} are consistent with this formula. In the weak triangle inequality for the operator norm, the best constant is $\sqrt2$ for $p=1$ (Theorem~\ref{thmweaksym}), and $1$ for $p=2$ and $p=\infty$, by Proposition~\ref{propweakqsym} and since $\||Z|_\vee\|_\infty=\|Z\|_\infty$. However, $Z\mapsto\||Z|_p\|_\infty$ does not seem to be a norm for $2<p<\infty$: numerically, the real matrices
$$
A=\begin{bmatrix} -1.07&-0.83\\ 0.12&1.07\end{bmatrix},\qquad B=\begin{bmatrix} -0.79&-0.72\\ 0.51&-0.15\end{bmatrix}
$$
give $\||A+B|_p\|_\infty>1.005\left(\||A|_p\|_\infty+\||B|_p\|_\infty\right)$ for $p=3$ and $p=4$. Is $w_p(\|\cdot\|_\infty)>1$ for all $p\in(2,\infty)$, so that $p=2$ would be a threshold, as for the trace norm? Is $w_p(\|\cdot\|_\infty)=2^{1/p-1/2}$ for $1\le p\le2$?
\end{ques}

\vskip 5pt
\begin{ques}\label{quesall} Let $c_p$ be the best constant in the strong triangle inequality for $|\cdot|_p$ valid for all symmetric norms. By Propositions~\ref{propallp} and \ref{proptrace}, $\max\{c_p(\|\cdot\|_\infty),\tau_p\}\le c_p\le2^{5/4}$ for $p\ge2$; in particular, $2\le\liminf_{p\to\infty}c_p\le\limsup_{p\to\infty}c_p\le2^{5/4}$. Is $c_p\le2$ for all $p$? Is $c_p=\max\{c_p(\|\cdot\|_\infty),\tau_p\}$, as it is for $p=1,2,\infty$?
\end{ques}

\vskip 5pt
We end with two problems on the weak triangle inequality for the symmetric modulus in small dimensions, and for the Hilbert--Schmidt norm.

\vskip 5pt
\begin{conj}\label{conjsmall} If $d=3$, the inequality of Theorem~\ref{thmweaksym} holds with the constant $5/4$; if $d=2$, it holds with the constant $\sqrt5/2$.
\end{conj}

\vskip 5pt
Both constants would be optimal, already for the operator norm and $m=2$ (Remark~\ref{remsmalldim}). Numerical optimization supports the conjecture, also for three summands, and, for $d=2$, for four and six summands. For $d=2$ and the operator norm, by Proposition~\ref{propperfect}, the best constant for all $m$ is $\sup N/\nu$, where $N=\||\cdot|_\sym\|_\infty$ and $\nu$ is the largest norm below $N$. This norm is weakly unitarily invariant but not unitarily invariant: the largest unitarily invariant norm below $N$ is $\|\cdot\|_1/2$, which only gives the constant $2$. Since $\kappa_2(N)\ge\sqrt5/2$ on $\bM_2$ and $\kappa_2(N)\ge5/4$ on $\bM_3$, for $N=\||\cdot|_\sym\|_\infty$, Conjecture~\ref{conjsmall} says in particular that $N$ is a perfect quasi-norm on $\bM_2$ and on $\bM_3$. The upper bound $\sqrt5/2$ amounts to finding a weakly unitarily invariant norm $\nu'$ on $\bM_2$ with $\nu'\le N\le\frac{\sqrt5}{2}\nu'$.

\vskip 5pt
\begin{ques}\label{quesHS} What is the best constant $\gamma$ in Theorem~\ref{thmHSbound}, valid for all $d$ and $m$? Thus $\sup_dc_2(d)\le\gamma\le(1+\sqrt{10})/3$. Numerically, $c_2(2)=1$, $c_2(3)\approx1.019$ and $c_2(4)\approx1.037$, and the values found for $d=5,6$ do not exceed $c_2(4)$; three summands give the same values. Is $X\mapsto\||X|_\sym\|_2$ a norm on $\bM_2$? Is it a perfect quasi-norm on $\bM_d$, so that its constant is $c_2(d)$? Is $\gamma=c_2(4)$? Is $\gamma$ smaller than Lee's constant $c_L(2)=\sqrt{(1+\sqrt2)/2}\approx1.0987$?
\end{ques}

\section*{Declaration of generative AI and AI-assisted technologies in the manuscript preparation process}

The AI assistant Claude (Anthropic) was used to carry out numerical experiments, to improve the presentation, and to assist with some of the proofs, in particular most of those of Sections~\ref{sec:inclcont} and \ref{sec:open}. The authors checked the mathematical content and take full responsibility for the publication.

\end{document}